\documentclass[12pt,british]{amsart}
\usepackage[T1]{fontenc}
\usepackage[applemac]{inputenc}
\usepackage{mathrsfs}
\usepackage{mathtools}
\usepackage{amstext}
\usepackage{amsthm}
\usepackage{amssymb}
\usepackage{stmaryrd}
\usepackage{stackrel}
\usepackage{geometry}
\makeatletter
\numberwithin{equation}{section}
\numberwithin{figure}{section}
\theoremstyle{definition}
\newtheorem*{example*}{\protect\examplename}
\theoremstyle{plain}
\newtheorem{thm}{\protect\theoremname}
\theoremstyle{remark}
\newtheorem{rem}[thm]{\protect\remarkname}
\theoremstyle{definition}
\newtheorem*{defn*}{\protect\definitionname}
\theoremstyle{plain}
\newtheorem{prop}[thm]{\protect\propositionname}
\theoremstyle{definition}
\newtheorem{defn}[thm]{\protect\definitionname}
\theoremstyle{definition}
\newtheorem{example}[thm]{\protect\examplename}
\theoremstyle{plain}
\newtheorem{lem}[thm]{\protect\lemmaname}
\theoremstyle{plain}
\newtheorem{cor}[thm]{\protect\corollaryname}

\usepackage{amscd}

\makeatother

\usepackage{babel}\addto\extrasfrench{\providecommand{\fg}{\ifdim\lastskip>\z@\unskip\fi~\frqq}}
\usepackage{tikz}

\usepackage{dsfont}

\usepackage[T1]{fontenc}
\usepackage{frcursive}
\usepackage{diagbox}

\allowdisplaybreaks[4]

\makeatother

\usepackage{babel}
\providecommand{\corollaryname}{Corollary}
\providecommand{\definitionname}{Definition}
\providecommand{\examplename}{Example}
\providecommand{\lemmaname}{Lemma}
\providecommand{\propositionname}{Proposition}
\providecommand{\remarkname}{Remark}
\providecommand{\theoremname}{Theorem}

\begin{document}
\begin{center}
{\Large\textbf{On p-th order vanishing Peirce polynomials}}\bigskip{}
\par\end{center}

\begin{center}
\textbf{Richard Varro} \bigskip{}
 
\par\end{center}

\textbf{Abstract} :{\small{} For algebras defined by homogeneous
or non-homogeneous polynomial identities and admitting a non
zero idempotent, the first-order Peirce polynomial is the polynomial
obtained from the linearisation of the identities after specialisation
to the idempotent and is used to obtain the Peirce decomposition
of these algebras. However, for some of these algebras the first-order
Peirce polynomial may be identically zero, the identities defining
such algebras are called evanescent. In such cases, we use the
second-order Peirce polynomial obtained from the second order
linearisation in a manner similar to that of the first-order
Peirce polynomial. But it can also happen that the second-order
Peirce polynomial is zero. In this paper, we present several
methods for expressing evanescent identities of degrees greater
than 8 and at all orders greater than 2.}{\small\par}

\medskip{}

\emph{Key words} : {\small Linearisation, polynomial identity,
algebraic systems, baric algebra, Peirce polynomial, evanescent
Peirce polynomial.}{\small\par}

\medskip{}

\section{Introduction}

Non-associative algebras are not necessarily associative algebras
in which the associative identity $\left(xy\right)z-x\left(yz\right)=0$
is replaced by one or more polynomial identities. These polynomial
identities can be homogeneous or not, univariate or multivariate,
with constant or variable coefficients. When these algebras are
commutative and admit an idempotent, the Peirce decomposition
is a fundamental tool in the structure theory of these algebras.
The Peirce decomposition is obtained from the Peirce polynomial
which is the characteristic polynomial of the left multiplication
operator $L_{e}:x\mapsto ex$, where $e\neq0$ is an idempotent.
The Peirce polynomial is derived from the first linearisation
of the identities defining the algebra, specialised to $e$.
The Peirce decomposition expresses the algebra as a direct sum
of eigenspaces of $L_{e}$. Next, what is called the fusion rules
of the algebra, that is the laws of multiplication among eigenspaces,
is deducted from the second linearisation of identities.

\medskip{}

However, there are algebras defined by polynomial identities
for which the Peirce polynomials are the null polynomial. In
\cite{Tka-18}, V. G. Tkachev called degenerate such identities,
in \cite{RV-20} we chose to call them evanescent, thereafter,
this name was also adopted by D. J. F. Fox and V. G. Tkachev
in \cite{FT-26}. In \cite{RV-20} we got algorithms for generating
sets of homogeneous and non-homogeneous evanescent identities.
While the Peirce decompositions of algebras verifying evanescent
identities are arbitrary, nevertheless, it remains possible to
express the fusion rules of these algebras by using a second-order
linearisation of the identities. However, in \cite{FT-26} the
authors provided an example of an identity whose second-order
linearisation is the null polynomial, in this case, the fusion
rules of these algebras are arbitrary.

\medskip{}

The aim of this paper is to define and study the notions of Peirce
polynomials and evanescent Peirce polynomials for orders greater
than 2. After some preliminaries where we summarise notations
and recall some results relating to non-associative monomials,
as well as homogeneous and non-homogeneous polynomial identities
which will be used later, in Section 3, by iterating the linearisation
process, we define the $p$-th order linearisations of homogeneous
or non-homogeneous multivariable polynomials, we present two
more direct methods for obtaining these linearisations and we
explore their properties. Next, in Section 4, in the case of
algebras admitting an idempotent, by specialising the $p$-th-order
linearisations, we define the $p$-th-order Peirce polynomial
as $p$-th-order linearisation that vanishes on the algebra,
furthermore, several methods are given for constructing evanescent
Peirce polynomials of order greater than 2.

\section{Preliminaries.}

Throughout this paper, $\Bbbk$ is a commutative field of characteristic
$\neq2$ and $\Bbbk$-algebras are assumed commutative. For any
$n\in\mathbb{N}^{*}$ we denote by $N_{n}$ the set $\left\{ 1,\ldots,n\right\} $.\medskip{}

Let $\mathbb{X}=\left\{ x_{n};n\in\mathbb{N}^{*}\right\} $ be
a countable set of symbols, we denote by $\mathfrak{M}\left(\mathbb{X}\right)$
the commutative non-associative groupoid generated by $\mathbb{X}$,
the elements of $\mathfrak{M}\left(\mathbb{X}\right)$ are finite
non-associative and commutative parenthesised words written using
elements of $\mathbb{X}$, they are called non-associative words
(or monomials). $\mathfrak{M}\left(\mathbb{X}\right)$ is equipped
with the binary concanetation operation, denoted $\cdot$, and
defined for all $x_{i},x_{j}\in\mathcal{\mathbb{X}}$ and $u,v\in\mathfrak{M}\left(\mathbb{X}\right)$
by:
\begin{align*}
x_{i}\cdot x_{j} & =x_{i}x_{j}, & x_{i}\cdot u & =x_{i}\left(u\right), & v\cdot x_{i} & =\left(v\right)x_{i}, & u\cdot v & =\left(u\right)\left(v\right).
\end{align*}

For a monomial $w\in\mathfrak{M}\left(\mathbb{X}\right)$, the
\emph{degree} of $w$ in $x_{i}\in\mathbb{X}$, denoted by $\left|w\right|_{x_{i}}$
or $\left|w\right|_{i}$, is the number of occurrences of $x_{i}$
in the monomial $w$, the degree of $w$ denoted $\left|w\right|$
is the length of the monomial $w$ in other words $\left|w\right|=\sum_{i\geq1}\left|w\right|_{i}$
and the \emph{type} of $w$ is $\left[\left|w\right|_{1},\ldots,\left|w\right|_{n},\ldots\right]$. 

\medskip{}

In order to extend the results on varieties of algebras to algebras
defined by non-homogeneous polynomial identities, in \cite{RV-20}
the groupoid $\left(\mathfrak{M}\left(\mathbb{X}\right),\cdot\right)$
is equipped with an algebraic system structure (\cite{Cohn-91},
chap 1) by defining on $\mathfrak{M}\left(\mathbb{X}\right)$
a non-commutative multiplication law noted $\star$ (this law
is used in \cite{BGM-97} to define generalised baric algebras):
for any $u,v,u',v',w\in\mathfrak{M}\left(\mathbb{X}\right)$
we define
\begin{align*}
\left(u\star v\right)\star w & =u\star\left(v\star w\right)=\left(u\cdot v\right)\star w;\\
\left(u\star v\right)\cdot w & =u\star\left(v\cdot w\right)=v\cdot\left(u\star w\right);\\
\left(u\star v\right)\cdot\left(u'\star v'\right) & =\left(u\cdot u'\right)\star\left(v\cdot v'\right);\\
\left(u\star v\right)\star\left(u'\star v'\right) & =\left(u\cdot v\right)\star\left(u'\star v'\right).
\end{align*}

We note $\left(\mathfrak{M}\left(\mathbb{X}\right),\cdot,\star\right)$
this algebraic system and to reduce the notation we will write
$\mathfrak{M}\left(\mathbb{X}\right)$ for $\left(\mathfrak{M}\left(\mathbb{X}\right),\cdot\right)$
when there is no risk of confusion. 

For all $u,v\in\left(\mathfrak{M}\left(\mathbb{X}\right),\cdot,\star\right)$
and $i\geq1$, we inductively define the degrees of the elements
of $\left(\mathfrak{M}\left(\mathbb{X}\right),\cdot,\star\right)$
by $\left|u\cdot v\right|_{i}=\left|u\star v\right|_{i}=\left|u\right|_{i}+\left|v\right|_{i}$.

\medskip{}

We have the analogous statement of Proposition 2 in \cite{Zh-Sl-Sh-82}
for the elements of $\left(\mathfrak{M}\left(\mathbb{X}\right),\cdot,\star\right)$.

Every element $w$ of $\left(\mathfrak{M}\left(\mathbb{X}\right),\cdot,\star\right)$
admits an unique decomposition in the form $w=w_{1}w_{2}$ or
$w=w_{1}\star w_{2}$ with $w_{1},w_{2}\in\left(\mathfrak{M}\left(\mathbb{X}\right),\cdot,\star\right)$
such that $\left|w_{1}\right|,\left|w_{2}\right|<\left|w\right|$.\medskip{}

From this we deduce that $\left(\mathfrak{M}\left(\mathbb{X}\right),\cdot,\star\right)=\mathfrak{M}\left(\mathbb{X}\right)\cup\left(\mathfrak{M}\left(\mathbb{X}\right)\star\mathfrak{M}\left(\mathbb{X}\right)\right)$.
Let $\left(\Bbbk\left(\mathbb{X}\right),\cdot,\star\right)$
be the free algebra generated by $\left(\mathfrak{M}\left(\mathbb{X}\right),\cdot,\star\right)$,
the elements of $\left(\Bbbk\left(\mathbb{X}\right),\cdot,\star\right)$
are of the form $f=\sum_{k\geq1}\alpha_{k}w_{k}$ with $w_{k}\in\mathfrak{M}\left(\mathbb{X}\right)$,
$\alpha_{k}\in K$ and the degree of $f$, noted $\left|f\right|$,
is $\left|f\right|=\max\left\{ \left|w_{k}\right|;\alpha_{k}\neq0\right\} $
and for all $x_{i}\in\mathbb{X}$, the degree of $f$ in $x_{i}$
is defined by $\left|f\right|_{i}=\max\left\{ \left|w_{k}\right|_{i};\alpha_{k}\neq0\right\} $.
We say that $f$ is \emph{homogeneous} if for all $x_{i}\in\mathbb{X}$
and $k\geq1$ we have $\left|w_{k}\right|_{i}=\left|f\right|_{i}$,
in other words, il all the monomials in $f$are of the same type.
If $\Bbbk\left(\mathbb{X}\right)$ denote the free algebra generated
by $\left(\mathfrak{M}\left(\mathbb{X}\right),\cdot\right)$
and by $\Bbbk\left(\mathbb{X}\right)^{\star}$ the one generated
by $\left(\mathfrak{M}\left(\mathbb{X}\right),\cdot\right)\star\left(\mathfrak{M}\left(\mathbb{X}\right),\cdot\right)$,
it follows that we have: $\left(\Bbbk\left(\mathbb{X}\right),\cdot,\star\right)=\Bbbk\left(\mathbb{X}\right)\oplus\Bbbk\left(\mathbb{X}\right)^{\star}$
and the elements of $\left(\Bbbk\left(\mathbb{X}\right),\cdot,\star\right)$
have the form: 
\[
\sum_{i}\alpha_{i}w_{i}+\sum_{j}\beta_{j}u_{j}\star v_{j},\quad\left(\alpha_{i},\beta_{j}\in\Bbbk;w_{i},u_{j},v_{j}\in\mathfrak{M}\left(\mathbb{X}\right)\right).
\]

\begin{example*}
With $\mathbb{X}=\left\{ x_{1},x_{2}\right\} $ by adding to
the identity $x_{1}x_{2}-x_{2}x_{1}$, the identity:

$x_{1}\left(\left(x_{1}x_{1}\right)x_{2}\right)-\left(x_{1}x_{1}\right)\left(x_{1}x_{2}\right)$
we define the commutative Jordan algebras;

$\left(x_{1}x_{1}\right)\left(x_{1}x_{1}\right)-x_{1}\left(x_{1}\left(x_{1}x_{1}\right)\right)$
corresponds to the commutative power associative algebras;

$\left(x_{1}x_{1}\right)\left(x_{1}x_{1}\right)-\left(x_{1}x_{1}\right)\star\left(x_{1}x_{1}\right)$
is the definition of commutative Bernstein algebras;

$\left(x_{1}x_{1}\right)\left(x_{1}x_{1}\right)-2x_{1}\star\left(x_{1}x_{1}\right)x_{1}+\left(x_{1}x_{1}\right)\star\left(x_{1}x_{1}\right)$
define the commutative backcrossing algebras.
\end{example*}
\emph{Weight functions} are nonzero algebra homomorphisms. A
$\Bbbk$-algebra $A$ endowed with a weight function $\omega:A\rightarrow\Bbbk$
is called \emph{baric}, we note this $\left(A,\omega\right)$,
and the image $\omega\left(x\right)$ of an element $x$ of $A$
is called the weight of $x$. 
\begin{rem}
\label{rem:embedding-baric}Any $\Bbbk$-algebra may be embedded
in a baric $\Bbbk$-algebra. Indeed, let $A$ be a $\Bbbk$-algebra,
we define on the vector space $\Bbbk\otimes A$ the multiplication
$\left(\alpha\otimes a\right)\left(\beta\otimes b\right)=\left(\alpha\beta\otimes ab\right)$
for $\alpha,\beta\in\Bbbk$, $a,b\in A$, with this the map $\omega\left(\alpha\otimes a\right)=\alpha$
is a weight function on $\Bbbk\otimes A$ and by the injective
map $a\mapsto1\otimes a$ we may identify $A$ with $\left\{ 1\right\} \otimes A$.\medskip{}
\end{rem}

The algebraic system structure defined on $\mathfrak{M}\left(\mathbb{X}\right)$,
induces on the commutative free non-associative algebra $\Bbbk\left(\mathbb{X}\right)$
an algebraic structure which allows to obtain for the classes
of baric algebras satisfying a given set of identities, similar
properties to those of the varieties of algebras. First we get
the analog of the substitution homomorphism of elements of $\mathbb{X}$
by elements of an algebra (\cite{Osborn-72}, prop. 1.1).\medskip{}

Let $\left(A,\omega\right)$ be a baric $\Bbbk$-algebra and
$\mathbb{X}=\left\{ x_{1},x_{2},\ldots,x_{n},\ldots\right\} $.
Given $\varrho:\mathbb{X}\rightarrow A$ a map, then there exists
a unique algebra homomorphism $\widehat{\varrho}$ from $\left(\Bbbk\left(\mathbb{X}\right),\cdot,\star\right)$
to $A$, called \emph{substitution map}, such that 
\begin{equation}
\widehat{\varrho}\left(x_{i}\right)=\varrho\left(x_{i}\right),\quad\widehat{\varrho}\left(x_{i}x_{j}\right)=\varrho\left(x_{i}\right)\varrho\left(x_{j}\right),\quad\widehat{\varrho}\left(x_{i}\star x_{j}\right)=\omega\left(\varrho\left(x_{i}\right)\right)\varrho\left(x_{j}\right).\label{eq:rh=0000F4-rho}
\end{equation}

This allows us to state the following definition.\medskip{}

Given $f$ an element of $\left(\Bbbk\left(\mathbb{X}\right),\cdot,\star\right)$
such as $f\neq0$. We say that a $\Bbbk$-algebra $A$ verify
the identity $f$ if we have: 
\begin{equation}
\widehat{\varrho}\left(f\right)=0,\label{eq:bar_id}
\end{equation}
for all substitution map $\varrho:\mathbb{X}\rightarrow A$.

\medskip{}

Let $\left(A,\omega\right)$ be a baric $\Bbbk$-algebra, we
note $H_{\left(A,\omega\right)}$ or more simply $H_{\omega}$,
the affine hyperplane $\left\{ x\in A:\omega\left(x\right)=1\right\} $
(cf. \cite{Ether-39}, \cite{WB-80}). Under certain conditions,
to show that a baric algebra $\left(A,\omega\right)$ verify
an identity $f$ it is enough to show that $A$ verify $f$ for
elements of weight 1.\medskip{}

Let $f\in\left(\Bbbk\left(\mathbb{X}\right),\cdot,\star\right)$.
If the field $\Bbbk$ verify $\text{\emph{card}}\left(\Bbbk^{*}\right)>\max\left\{ \left|f\right|_{i};i\geq1\right\} $,
then a baric $\Bbbk$-algebra $\left(A,\omega\right)$ verify
the identity $f$ if and only if we have
\[
\widehat{\varrho}\left(f\right)=0,
\]
 for all substitution map $\varrho:\mathbb{X}\rightarrow H_{\omega}$.

It follows from the definition of the substitution map that the
identities verified by a baric algebra $\left(A,\omega\right)$
are of the form
\[
\sum_{k=1}^{m}\alpha_{k}\omega\left(a_{1}\right)^{\left|f\right|_{1}-\left|w_{k}\right|_{1}}\text{…}\;\omega\left(a_{n}\right)^{\left|f\right|_{n}-\left|w_{k}\right|_{n}}w_{k}\left(a_{1},\text{…},a_{n}\right)=0,\quad\forall a_{1},\text{…},a_{n}\in A.
\]
and according to the above result it verifies on $H_{\left(A,\omega\right)}$
a not necessary homogeneous polynomial identity of type
\[
\sum_{k=1}^{m}\alpha_{k}w_{k},
\]
where $\alpha_{k}\in\Bbbk$, $\alpha_{k}\neq0$, $\sum_{k=1}^{m}\alpha_{k}=0$
and $w_{k}\in\mathfrak{M}\left(\mathbb{X}\right)$ for all $k\in N_{m}$.\medskip{}

The introduction of the multiplicative law $\star$ in $\mathfrak{M}\left(\mathbb{X}\right)$
allows to obtain for identities verified by baric algebras the
following result, which is known for the varieties of algebras
(cf. \cite{Zh-Sl-Sh-82}, Theorem 3)\medskip{}

Let $f\in\left(\Bbbk\left(\mathbb{X}\right),\cdot,\star\right)$
be an identity verified by a baric $\Bbbk$-algebra $\left(A,\omega\right)$.
If the field $\Bbbk$ verify the condition $\text{\emph{card}}\left(\Bbbk^{*}\right)>\max\left\{ \left|f\right|_{i};i\geq1\right\} $
then each homogeneous component of $f$ is an identity verified
by $A$.
\begin{rem}
\label{rem:Card(K*)} Given the importance of the two previous
results, it will now be assumed that the cardinality of the field
$\Bbbk$ satisfies the condition stated in these results.
\end{rem}

Given $f\in\Bbbk\left(\mathbb{X}\right)$, $f=\sum_{k\geq1}\alpha_{k}w_{k}$,
we call \emph{homogenisation} of $f$, the polynomial $f^{\star}\in\left(\Bbbk\left(\mathbb{X}\right),\cdot,\star\right)$
defined by:
\[
f^{\star}=\sum_{k\geq1}\alpha_{k}\widetilde{w}_{k}\star w_{k},
\]
where for all $k,i\geq1$ we have $\widetilde{w}_{k}\in\mathfrak{M}\left(\mathbb{X}\right)$
with $\left|\widetilde{w}_{k}\right|_{i}=\left|f\right|_{i}-\left|w_{k}\right|_{i}$
.
\begin{rem}
It is clear that if a polynomial $f\in\Bbbk\left(\mathbb{X}\right)$
is homogeneous, then we have $f^{*}=f$. 
\end{rem}

Let $\left(A,\omega\right)$ be a $\Bbbk$-algebra and let $f\in\Bbbk\left(\mathbb{X}\right)$
be a polynomial, the following statements are equivalent

\emph{i}) $A$ verifies all homogenisation $f^{\star}$ of $f$,

ii) A verifies one homogenisation $f^{\star}$ of $f$,

iii) we have $\widehat{\varrho}\left(f\right)=0$ for any map
$\varrho:\mathbb{X}\rightarrow H_{\omega}$.

\medskip{}

This result naturally leads to the following definition.
\begin{defn*}
Let $\left(A,\omega\right)$ be a baric $\Bbbk$-algebra and
let $f\in\Bbbk\left(\mathbb{X}\right)$, we say that $f$ is
an identity verified by $A$ if the algebra $A$ satisfies any
homogenisation of $f$.
\end{defn*}
Therefore, according to these results, we can now assume that
all the polynomials studied are homogeneous and we give below
a characteristic property of homogeneous polynomial identities.
\begin{prop}
\label{prop:sum_coeff_id}Given $f\left(x_{1},\ldots,x_{n}\right)\in\left(\Bbbk\left(\mathbb{X}\right),\cdot,\star\right)$
a homogeneous polynomial such that $f=\sum_{k=1}^{m}\alpha_{k}w_{k}$
where $\alpha_{k}\in\Bbbk$, $\alpha_{k}\neq0$, and $w_{k}\in\left(\mathfrak{M}\left(\mathbb{X}\right),\cdot,\star\right)$
for all $k\in N_{m}$. If $f$ is an identity verified by an
algebra $A$ then we have $\sum_{k=1}^{m}\alpha_{k}=0$.
\end{prop}

\begin{proof}
If the algebra $A$ is baric, then $A$ is equipped with a weight
function $\omega:A\rightarrow\Bbbk$. There is $a\in A$ such
that $\omega\left(a\right)=1$, let $\varrho:\mathbb{X}\rightarrow A$
be the substitution map defined by $\varrho\left(x_{i}\right)=a$,
we get $\widehat{\varrho}\left(f\right)=\sum_{k=1}^{m}\alpha_{k}\widehat{\varrho}\left(w_{k}\right)=0$,
by applying the weight function $\omega$ on this identity we
get $\omega\left(\widehat{\varrho}\left(f\right)\right)=\sum_{k=1}^{m}\alpha_{k}\omega\left(\widehat{\varrho}\left(w_{k}\right)\right)=0$,
but for all $k\in N_{m}$ we have $\omega\left(\widehat{\varrho}\left(w_{k}\right)\right)=1$
therefore we got $\sum_{k=1}^{m}\alpha_{k}=0$ .

If $A$ is not baric, according to the remark \ref{rem:embedding-baric}
we consider the algebra $\Bbbk\otimes A$ equipped with the weight
function $\omega\left(\alpha\otimes a\right)=a$ . Given $a\in A$,
$a\neq0$ and the substitution maps $\varrho:\mathbb{X}\rightarrow A$
defined by $\varrho\left(x_{i}\right)=a$ and $\vartheta:\mathbb{X}\rightarrow\Bbbk\otimes A$
such that $\vartheta\left(x_{i}\right)=1\otimes\varrho\left(x_{i}\right)=1\otimes a$.
For all $k\in N_{m}$ we have $\widehat{\vartheta}\left(w_{k}\right)=1\otimes\widehat{\varrho}\left(w_{k}\right)$,
and $\omega\left(\widehat{\vartheta}\left(w_{k}\right)\right)=1$
therefore, $\widehat{\vartheta}\left(f\right)=1\otimes\widehat{\varrho}\left(f\right)=\sum_{k=1}^{m}\alpha_{k}1\otimes\widehat{\varrho}\left(w_{k}\right)=0$
and after applying the weight function $\omega$ on this identity
we get $\omega\left(\widehat{\varrho}\left(f\right)\right)=\sum_{k=1}^{m}\alpha_{k}=0$. 
\end{proof}

\section{Linearisations of order $p$}

Let $\mathbb{X}=\left\{ x_{k};k\in\mathbb{N},k\geq1\right\} $
and a polynomial $f\left(x_{1},\ldots,x_{i},\ldots x_{n}\right)\in\left(\Bbbk\left(\mathbb{X}\right),\cdot,\star\right)$.
For any $y\in\mathbb{X}$ we consider $f\left(x_{1},\ldots,x_{i}+y,\ldots x_{n}\right)\in\left(\Bbbk\left(\mathcal{\mathbb{X}}\right),\cdot,\star\right)$,
the development of the polynomial $f\left(x_{1},\ldots,x_{i}+\lambda y,\ldots x_{n}\right)$
is written as the sum of homogeneous polynomials, denoted $f_{x_{i},k}$:
\[
f\Bigl(x_{1},\ldots,x_{i-1},x_{i}+\lambda y,x_{i+1},\ldots x_{n}\Bigr)=\sum_{k=0}^{\left|f\right|_{x_{i}}}\lambda^{k}f_{x_{i},k}\left(x_{1},\ldots,x_{n},y\right),
\]
where for all $0\leq k\leq\left|f\right|_{x_{i}}$ we have $f_{x_{i},k}\in\left(\Bbbk\left(\mathbb{X}\right),\cdot,\star\right)$
such that
\begin{equation}
\Bigl|f_{x_{i},k}\Bigr|_{x_{j}}=\begin{cases}
\left|f\right|_{x_{j}} & \text{if }j\neq i,\\
\left|f\right|_{x_{i}}-k & \text{if }j=i,
\end{cases}\text{ and }\Bigl|f_{x_{i},k}\Bigr|_{y}=\begin{cases}
k & \text{if }y\neq x_{i}\\
\left|f\right|_{x_{i}}-k & \text{if }y=x_{i}
\end{cases}.\label{eq:degree of f_xi,k}
\end{equation}
In particular $f_{x_{i},0}=f$ . The polynomial $f_{x_{i},1}$
plays a fundamental role in the construction of Peirce polynomials.
\medskip{}

\textbf{Notation}. Given $f\left(x_{1},\ldots,x_{n}\right)\in\left(\Bbbk\left(\mathbb{X}\right),\cdot,\star\right)$,
throughout this paper, to make writing easier we shall use the
following notation. For each $1\leq i\leq n$ we denote $y_{i}=x_{n+i}$.

\medskip{}

For any $f\left(x_{1},\ldots,x_{n}\right)\in\left(\Bbbk\left(\mathbb{X}\right),\cdot,\star\right)$
we define recursively the sequence $\left(\mathscr{L}_{x_{i}}^{p}\left(f\right)\right)_{p\geq0}$
by 
\begin{align*}
\mathscr{L}_{x_{i}}^{0}\left(f\right)\left(x_{1},\ldots,x_{n}\right) & =f_{x_{i},0}\left(f\right)\left(x_{1},\ldots,x_{n}\right)=f\left(x_{1},\ldots,x_{n}\right),\\
\mathscr{L}_{x_{i}}^{p}\left(f\right)\left(x_{1},\ldots,x_{n},y_{1},\ldots,y_{p}\right) & =\left(\mathscr{L}_{x_{i}}^{p-1}\left(f\right)\right)_{x_{i},1}\left(x_{1},\ldots,x_{n},y_{1},\ldots,y_{p}\right),\quad\left(p\geq1\right).
\end{align*}

\medskip{}

\begin{defn}
Let $f\left(x_{1},\ldots,x_{n}\right)\in\left(\Bbbk\left(\mathbb{X}\right),\cdot,\star\right)$,
for any $i\in N_{n}$ and $1\leq p\leq\left|f\right|_{i}$, the
polynomial $\mathscr{L}_{x_{i}}^{p}\left(f\right)$ is called
the $p$-\emph{th order linearisation} of$f$ on $x_{i}$.
\end{defn}

\begin{example}
For the identity $f\left(x\right)=x^{2}x^{2}-x^{4}$ , using
$\mathbb{X}=\left\{ x,y,z,t\right\} $ the linearisations of
$f$ on $x$ are
\begin{align*}
\mathscr{L}_{x}^{1}\left(f\right)\left(x,y\right) & =4x^{2}\left(xy\right)-2\left(\left(xy\right)x\right)x-\left(x^{2}y\right)x-x^{3}y;\\
\mathscr{L}_{x}^{2}\left(f\right)\left(x,y,z\right) & =8\left(xy\right)\left(xz\right)+4x^{2}\left(yz\right)-2\left[\left(xy\right)z+\left(xz\right)y+\left(yz\right)x\right]x\\
 & \hspace*{5mm}-\left(x^{2}z+2\left(xz\right)x\right)y-\left(x^{2}y+2\left(xy\right)x\right)z;\\
\mathscr{L}_{x}^{3}\left(f\right)\left(x,y,z,t\right) & =8\left(xy\right)\left(zt\right)+8\left(xz\right)\left(yt\right)+8\left(xt\right)\left(yz\right)-2\left[\left(yz\right)t+\left(yt\right)z+\left(zt\right)y\right]x\\
 & \hspace*{3mm}-2\left[\left(zt\right)x+\left(xz\right)t+\left(xt\right)z\right]y-2\left[\left(xy\right)t+\left(xt\right)y+\left(yt\right)x\right]z\\
 & \hspace*{3mm}-2\left[\left(xy\right)z+\left(xz\right)y+\left(yz\right)x\right]t.
\end{align*}

For the 2-periodic and order 0 Bernstein algebra defined by the
identity $f\left(x\right)=x^{2}x^{2}-x$ which gives $f^{*}\left(x\right)=x^{2}x^{2}-x^{3}\star x$,
with $\mathbb{X}=\left\{ x,y,z,t\right\} $ we get the following
linearisations of order 1, 2 and 3 on $x$:
\begin{align*}
\mathscr{L}_{x}^{1}\left(f^{*}\right)\left(x,y\right) & =4x^{2}\left(xy\right)-\left(x^{2}y+2\left(xy\right)x\right)\star x-x^{3}\star y;\\
\mathscr{L}_{x}^{2}\left(f^{*}\right)\left(x,y,z\right) & =8\left(xy\right)\left(xz\right)+4x^{2}\left(yz\right)-2\left(\left(xy\right)z+\left(xz\right)y+\left(yz\right)x\right)\star x\\
 & \hspace*{3mm}-\left(x^{2}y+2\left(xy\right)x\right)\star z-\left(x^{2}z+2\left(xz\right)x\right)\star y;\\
\mathscr{L}_{x}^{3}\left(f^{*}\right)\left(x,y,z,t\right) & =8\left(xy\right)\left(zt\right)+8\left(xz\right)\left(yt\right)+8\left(xt\right)\left(yz\right)-2\left(\left(yz\right)t+\left(yt\right)z+\left(zt\right)y\right)\star x\\
 & \hspace*{3mm}-2\left(\left(xz\right)t+\left(xt\right)z+\left(zt\right)x\right)\star y-2\left(\left(xy\right)t+\left(xt\right)y+\left(yt\right)x\right)\star z\\
 & \hspace*{3mm}-2\left(\left(xy\right)z+\left(xz\right)y+\left(yz\right)x\right)\star t.
\end{align*}
\end{example}

\begin{prop}
\label{prop:Lin=000026Identity}Let $A$ be a $\Bbbk$-algebra
verifying an identity $f\left(x_{1},\ldots,x_{n}\right)\in\left(\Bbbk\left(\mathbb{X}\right),\cdot,\star\right)$,
if $\text{\emph{card}}\left(\Bbbk^{*}\right)>\max\left\{ \left|f\right|_{x_{i}};i\geq1\right\} $
then for any $i\geq1$ and $1\leq p\leq\left|f\right|_{x_{i}}$,
each $p$-th order linearisation of $f$ on $x_{i}$ is an identity
verified by $A$.
\end{prop}

\begin{proof}
It was shown in \cite{RV-20} (proposition 19) that, if the cardinality
of the field $\Bbbk$ satisfies the above condition, then if
$f\left(x_{1},\ldots,x_{n}\right)$ is an identity satisfied
by a $\Bbbk$-algebra $A$, for any $x_{i}$, first linearisation
$\mathscr{L}_{x_{i}}^{1}\left(f\right)$ of $f$ is an identity
satisfied by $A$. So, by applying this result to the polynomial
$\mathscr{L}_{x_{i}}^{1}\left(f\right)$ regarded as an identity
verified by $A$ we get that the second linearisation $\mathscr{L}_{x_{i}}^{2}\left(f\right)$
of $f$ is also an identity verified by $A$. And by repeating
this result recursively, we prove that all linearisations of
$f$ are identities satisfied by $A$.
\end{proof}
Let $f\in\left(\Bbbk\left(\mathbb{X}\right),\cdot,\star\right)$,
the development of the polynomial $f\Bigl(x_{1},\ldots,x_{i}+\sum_{j=1}^{p}\lambda_{j}y_{j},\ldots,x_{n}\Bigr)$
for any $\lambda_{1},\ldots,\lambda_{p}\in\Bbbk$, is sum of
polynomials of the form $\lambda_{1}^{j_{1}}\ldots\lambda_{p}^{j_{p}}f_{\left(j_{1},\ldots,j_{p}\right)}\left(x_{1},\ldots,x_{n},y_{1},\ldots,y_{p}\right)$
where $j_{k}=\left|f_{\left(j_{1},\ldots,j_{p}\right)}\right|_{y_{k}}$.
Using this fact we obtain the following result, which provides
another way of calculating polynomials $\mathscr{L}_{x_{i}}^{p}\left(f\right)$.
To simplify the notation, we write $\left(1\right)_{p}$ for
$\left(1,\ldots,1\right)\in\mathbb{N}^{p}$.
\begin{prop}
Let $f\left(x_{1},\ldots,x_{n}\right)\in\left(\Bbbk\left(\mathbb{X}\right),\cdot,\star\right)$,
then for any $i\in N_{n}$ and for any integer $p\geq1$ we have
\[
f_{\left(1\right)_{p}}\left(x_{1},\ldots,x_{n},y_{1},\ldots,y_{p}\right)=\mathscr{L}_{x_{i}}^{p}\left(f\right)\left(x_{1},\ldots,x_{n},y_{1},\ldots,y_{p}\right).
\]
\end{prop}

\begin{proof}
If $p=1$, it is clear that 
\[
f_{\left(1\right)}\left(x_{1},\ldots,x_{n},y_{1}\right)=f_{x_{i},1}\left(x_{1},\ldots,x_{n},y_{1}\right)=\mathscr{L}_{x_{i}}^{1}\left(f\right)\left(x_{1},\ldots,x_{n},y_{1}\right).
\]

If the result is true for a given $p\geq1$, using the notation
introduced above, we have, on the one hand,
\begin{align*}
f\Bigl(x_{1},..,x_{i}+\sum_{k=1}^{p+1}\lambda_{k}y_{k},..,x_{n}\Bigr) & =\sum_{\left(j_{1},\ldots,j_{p+1}\right)}\lambda_{1}^{j_{1}}\cdots\lambda_{p}^{j_{p+1}}f_{\left(j_{1},\ldots,j_{p+1}\right)}\left(x_{1},..,x_{n},y_{1},..,y_{p+1}\right)
\end{align*}
and on the other hand,
\begin{align*}
f\Bigl(x_{1},..,x_{i}+\sum_{k=1}^{p+1}\lambda_{k}y_{k},..,x_{n}\Bigr) & =f\bigl(x_{1},..,\bigl(x_{i}+\lambda_{p+1}y_{p+1}\bigr)+\sum_{k=1}^{p}\lambda_{k}y_{k},..,x_{n}\bigr)\\
 & =f\bigl(x_{1},\ldots,x_{n}\bigr)\\
 & \qquad+\lambda_{1}\cdots\lambda_{p}f_{\left(1\right)_{p}}\bigl(x_{1},..,x_{i}+\lambda_{p+1}y_{p+1},..,x_{n},y_{1},..y_{p}\bigr)+\cdots
\end{align*}
 by the induction hypothesis we have
\begin{align*}
f_{\left(1\right)_{p}}\bigl(x_{1},..,x_{i}+\lambda_{p+1}y_{p+1},..x_{n},y_{1},\ldots y_{p}\bigr) & =\mathscr{L}_{x_{i}}^{p}\left(f\right)\bigl(x_{1},..,x_{i}+\lambda_{p+1}y_{p+1},..,x_{n},y_{1},..y_{p}\bigr)\\
 & =\lambda_{p+1}\left(\mathscr{L}_{x_{i}}^{p}\left(f\right)\right)_{x_{i},1}\bigl(x_{1},\ldots,x_{n},y_{1},\ldots y_{p+1}\bigr)\\
 & =\lambda_{p+1}\mathscr{L}_{x_{i}}^{p+1}\left(f\right)\bigl(x_{1},\ldots,x_{n},y_{1},\ldots y_{p+1}\bigr),
\end{align*}
which gives the result.
\end{proof}
In what follows, we give some properties about degrees, invariance
under permutation of variables, relations between two different
orders of linearisations and the linearisation of the product
of two polynomials.
\begin{prop}
\label{prop:Prop_of_L^p}Let $f\left(x_{1},\ldots,x_{n}\right)\in\left(\Bbbk\left(\mathbb{X}\right),\cdot,\star\right)$. 

a) For any $i\in N_{n}$ and $1\leq p\leq\bigl|f\bigr|_{x_{i}}$
\[
\left|\mathscr{L}_{x_{i}}^{p}\left(f\right)\right|_{x_{k}}=\begin{cases}
\left|f\right|_{x_{k}} & \text{if }k\neq i\\
\left|f\right|_{x_{i}}-p & \text{if }k=i
\end{cases}\text{ and for }j\in N_{p},\left|\mathscr{L}_{x_{i}}^{p}\left(f\right)\right|_{y_{j}}=\begin{cases}
1 & \text{if }y_{j}\neq x_{i}\\
\left|f\right|_{x_{i}}-p & \text{if }y_{j}=x_{i}
\end{cases}.
\]

b) If $\left|f\right|_{x_{i}}=0$ then for any $p\geq1$ 
\[
\mathscr{L}_{x_{i}}^{p}\left(f\right)\left(x_{1},\ldots,x_{n},y_{1},\ldots,y_{p}\right)=0.
\]

c) For any $p>\left|f\right|_{x_{i}}$ 
\begin{align*}
\mathscr{L}_{x_{i}}^{p}\left(f\right)\left(x_{1},\ldots,x_{n},y_{1},\ldots,y_{\left|f\right|_{x_{i}}},\ldots,y_{p}\right) & =0.
\end{align*}

d) For any permutation $\sigma$ of $N_{p}$, 
\begin{align*}
\mathscr{L}_{x_{i}}^{p}\left(f\right)\left(x_{1},\ldots,x_{n},y_{\sigma\left(1\right)},\ldots,y_{\sigma\left(p\right)}\right)=\mathscr{L}_{x_{i}}^{p}\left(f\right)\left(x_{1},\ldots,x_{n},y_{1},\ldots,y_{p}\right).
\end{align*}

e) For any $1\leq k\leq\left|f\right|_{x_{i}}$ if we assume
$y_{k}=x_{i}$ we get 
\[
\mathscr{L}_{x_{i}}^{p}\left(f\right)\left(x_{1},..,x_{n},y_{1},..,y_{p}\right)=\left(\left|f\right|_{x_{i}}-p+1\right)\mathscr{L}_{x_{i}}^{p-1}\left(f\right)\left(x_{1},..,x_{n},y_{1},..,y_{p-1}\right).
\]

f) Let $\mathfrak{P}\left(N_{p}\right)$ be the power set of
$N_{p}$, for any $i\in N_{n}$
\[
\mathscr{L}_{x_{i}}^{p}\left(f\times g\right)\left(x_{j},y_{k}\right)_{\begin{subarray}{c}
j\in N_{n}\\
k\in N_{p}
\end{subarray}}=\sum_{P\in\mathfrak{P}\left(N_{p}\right)}\mathscr{L}_{x_{i}}^{\left|P\right|}\left(f\right)\left(x_{j},y_{k}\right)_{\begin{subarray}{c}
j\in N_{n}\\
k\in P
\end{subarray}}\times\mathscr{L}_{x_{i}}^{p-\left|P\right|}\left(g\right)\left(x_{j},y_{k}\right)_{\begin{subarray}{c}
j\in N_{n}\\
k\in N_{p}\setminus P
\end{subarray}}.
\]
\end{prop}

\begin{proof}
\emph{a}) It follows recursively from (\ref{eq:degree of f_xi,k}). 

\emph{b}) If $\left|f\right|_{x_{i}}=0$ then It is not possible
to make a substitution for the variable $x_{i}$ in the polynomial
$f$.

\emph{c}) According to the result \emph{a}) we have $\left|\mathscr{L}_{x_{i}}^{p}\left(f\right)\right|_{x_{i}}=0$
if $p=\left|f\right|_{x_{i}}$ and and the result follows from
\emph{b}).

\emph{d}) We have 
\begin{align*}
f\Bigl(x_{1},\ldots,x_{i}+\sum_{k=1}^{p}\lambda_{k}y_{k},\ldots,x_{n}\Bigr) & =\sum_{\left(j_{1},\ldots,j_{p}\right)}\lambda_{1}^{j_{1}}\cdots\lambda_{p}^{j_{p}}f\left(x_{1},\ldots,x_{n},y_{1},\ldots,y_{p}\right)\\
f\Bigl(x_{1},..x_{i}+\sum_{k=1}^{p}\lambda_{\sigma\left(k\right)}y_{\sigma\left(k\right)},..,x_{n}\Bigr) & =\sum_{\left(j_{1},\ldots,j_{p}\right)}\lambda_{\sigma\left(1\right)}^{j_{1}}\cdots\lambda_{\text{\ensuremath{\sigma\left(p\right)}}}^{j_{p}}f\left(x_{1},..,x_{n},y_{\sigma\left(1\right)},..,y_{\sigma\left(p\right)}\right)
\end{align*}
but when $\left(j_{1},\ldots,j_{p}\right)=\left(1,\ldots,1\right)$
we have $\lambda_{1}^{j_{1}}\cdots\lambda_{p}^{j_{p}}=\lambda_{\sigma\left(1\right)}^{j_{1}}\cdots\lambda_{\text{\ensuremath{\sigma\left(p\right)}}}^{j_{p}}$,
which proves the result.

\emph{e}) According to \emph{d}) we can assume that $k=p$. The
degree of $\mathscr{L}_{x_{i}}^{p-1}\left(f\right)\left(x_{1},..,x_{n},y_{1},..,y_{p-1}\right)$
on $x_{i}$ is $n-\left(p-1\right)$, therefore, the linearisation
of each monomial of $\mathscr{L}_{x_{i}}^{p-1}\left(f\right)$
gives $n-p+1$ monomials for $\mathscr{L}_{x_{i}}^{p}\left(f\right)\left(x_{1},..,x_{n},y_{1},..,y_{p}\right)$.
When we assume that $y_{p}=x_{i}$ in $\mathscr{L}_{x_{i}}^{p}\left(f\right)$
we get the polynomial $\mathscr{L}_{x_{i}}^{p-1}\left(f\right)$
and each monomial of $\mathscr{L}_{x_{i}}^{p}\left(f\right)$
gives for $\mathscr{L}_{x_{i}}^{p-1}\left(f\right)$ the same
monomial repeated $n-p+1$ times.

\emph{f}) In the development of $\left(f\times g\right)\left(x_{1,}..,x_{i}+\sum_{k=1}^{p}\lambda_{k}y_{k},..,x_{n}\right)$
the term $\left(\prod_{k=1}^{p}\lambda_{k}\right)$ can be written,
for any $P\in\mathfrak{P}\left(N_{p}\right)$, in the following
forms $\left(\prod_{k\in P}\lambda_{k}\right)\bigl(\prod_{k\in N_{p}\setminus P}\lambda_{k}\bigr)$
therefore, we have $\left(f\times g\right)_{\left(1\right)_{p}}=\sum_{P\in\mathfrak{P}\left(N_{p}\right)}\left(f\right)_{\left(1\right)_{k\in P}}\times\left(g\right)_{\left(1\right)_{k\in N_{p}\setminus P}}$
.
\end{proof}
Let us illustrate the result \emph{g}) of the previous proposition
with an example.
\begin{example}
Given $f\left(x\right)=\left(x^{2}\right)^{3}$. With $\mathbb{X}=\left\{ x,y_{1},y_{2},y_{3}\right\} $
we get the following linearisations on $x$: $\mathscr{L}_{x}^{1}\left(x^{2}\right)\left(x,y_{i}\right)=2xy_{i}$
and $\mathscr{L}_{x}^{2}\left(x^{2}\right)\left(x,y_{i},y_{j}\right)=2y_{i}y_{j}$.
From the result c) we have $\mathscr{L}_{x}^{3}\left(x^{2}\right)\left(x,y_{1},y_{2},y_{3}\right)=0$.By
applying the result \emph{g}) we get
\begin{align*}
{\footnotesize {\small {\small {\small {\small {\small \mathscr{L}_{x}^{1}\bigl(x^{2}x^{2}\bigr)\left(x,y_{1}\right)}}}}}} & {\footnotesize ={\small {\small {\small {\small {\small 2\mathscr{L}_{x}^{1}\left(x^{2}\right)\left(x,y_{1}\right)\mathscr{L}_{x}^{0}\left(x^{2}\right)\left(x\right)=4x^{2}\left(xy_{1}\right),}}}}}}\\
{\footnotesize {\small {\small {\small {\small \mathscr{L}_{x}^{2}\bigl(x^{2}x^{2}\bigr)\left(x,y_{1},y_{2}\right)}}}}} & ={\footnotesize {\small {\small {\small {\small 2\mathscr{L}_{x}^{2}\bigl(x^{2}\bigr)\left(x,y_{1},y_{2}\right)\mathscr{L}_{x}^{0}\bigl(x^{2}\bigr)\left(x\right)+2\mathscr{L}_{x}^{1}\bigl(x^{2}\bigr)\left(x,y_{1}\right)\mathscr{L}_{x}^{1}\bigl(x^{2}\bigr)\left(x,y_{2}\right)}}}}}\\
{\footnotesize {\small {\small {\small }}}} & ={\footnotesize {\small {\small {\small {\small 4x^{2}\left(y_{1}y_{2}\right)+8\left(xy_{1}\right)\left(xy_{2}\right),}}}}}\\
{\footnotesize {\small {\small {\small \mathscr{L}_{x}^{3}\bigl(x^{2}x^{2}\bigr)\left(x,y_{1},y_{2},y_{3}\right)}}}} & =2\mathscr{L}_{x}^{3}\bigl(x^{2}\bigr)\left(x,y_{1},y_{2},y_{3}\right)\mathscr{L}_{x}^{0}\bigl(x^{2}\bigr)\left(x\right)\\
 & +2\mathscr{L}_{x}^{2}\bigl(x^{2}\bigr)\left(x,y_{1},y_{2}\right)\mathscr{L}_{x}^{1}\bigl(x^{2}\bigr)\left(x,y_{3}\right)\\
{\footnotesize {\small }} & +2\mathscr{L}_{x}^{2}\bigl(x^{2}\bigr)\left(x,y_{1},y_{3}\right)\mathscr{L}_{x}^{1}\bigl(x^{2}\bigr)\left(x,y_{2}\right)\\
 & +2\mathscr{L}_{x}^{2}\bigl(x^{2}\bigr)\left(x,y_{2},y_{3}\right)\mathscr{L}_{x}^{1}\bigl(x^{2}\bigr)\left(x,y_{1}\right)\\
{\footnotesize {\small }} & ={\footnotesize {\small 8\left(xy_{3}\right)\left(y_{1}y_{2}\right)+8\left(xy_{2}\right)\left(y_{1}y_{3}\right)+8\left(xy_{1}\right)\left(y_{2}y_{3}\right)}}\\
{\footnotesize {\small \mathscr{L}_{x}^{4}\bigl(x^{2}x^{2}\bigr)\left(x,y_{1},\ldots,y_{4}\right)}} & =2\mathscr{L}_{x}^{2}\bigl(x^{2}\bigr)\left(x,y_{1},y_{2}\right)\mathscr{L}_{x}^{2}\bigl(x^{2}\bigr)\left(x,y_{3},y_{4}\right)\\
 & +2\mathscr{L}_{x}^{2}\bigl(x^{2}\bigr)\left(x,y_{1},y_{3}\right)\mathscr{L}_{x}^{2}\bigl(x^{2}\bigr)\left(x,y_{2},y_{4}\right)\\
{\footnotesize {\small }} & {\footnotesize {\small +2\mathscr{L}_{x}^{2}\bigl(x^{2}\bigr)\left(x,y_{1},y_{4}\right)\mathscr{L}_{x}^{2}\bigl(x^{2}\bigr)\left(x,y_{2},y_{3}\right)}}\\
{\footnotesize {\small }} & ={\footnotesize {\small 8\left(y_{3}y_{4}\right)\left(y_{1}y_{2}\right)+8\left(y_{2}y_{4}\right)\left(y_{1}y_{3}\right)+8\left(y_{1}y_{4}\right)\left(y_{2}y_{3}\right)}}
\end{align*}

From the linearisations of $x^{2}$ and $x^{2}x^{2}$, we can
immediately write the 5-th order linearisation of $\left(x^{2}\right)^{3}$.
According to result c) of the proposition \ref{prop:Prop_of_L^p}
we have $\mathscr{L}_{x}^{k}\bigl(x^{2}x^{2}\bigr)\left(x,y_{1},\ldots,y_{k}\right)=0$
if $k=5$ and $\mathscr{L}_{x}^{k}\bigl(x^{2}\bigr)\left(x,y_{1},\ldots,y_{k}\right)=0$
if $k\geq3$, therefore we get
\begin{align*}
\mathscr{L}_{x}^{5}\bigl(\left(x^{2}\right)^{3}\bigr)\left(x,y_{1},..,y_{5}\right) & =\sum_{1\leq k\leq5}\mathscr{L}_{kx}^{4}\bigl(x^{2}x^{2}\bigr)\left(x,\ldots\widehat{y_{k}}\ldots\right)\mathscr{L}_{x}^{1}\left(x^{2}\right)\left(x,y_{k}\right)\\
 & \qquad+\sum_{1\leq i\leq j\leq5}\mathscr{L}_{x}^{3}\bigl(x^{2}x^{2}\bigr)\left(x,\ldots,\widehat{y_{i}},\widehat{y_{j}},\ldots\right)\mathscr{L}_{x}^{2}\left(x^{2}\right)\left(x,y_{i},y_{j}\right)\\
 & ={\small {\small 16}\left(xy_{1}\right)\left\langle y_{2},y_{3},y_{4},y_{5}\right\rangle +16\left(xy_{2}\right)\left\langle y_{1},y_{3},y_{4},y_{5}\right\rangle +16\left(xy_{3}\right)\left\langle y_{1},y_{2},y_{4},y_{5}\right\rangle }\\
 & +16\left(xy_{4}\right)\left\langle y_{1},y_{2},y_{3},y_{5}\right\rangle +16\left(xy_{5}\right)\left\langle y_{1},y_{2},y_{3},y_{4}\right\rangle +16\left(y_{1}y_{2}\right)\left\langle x,y_{3},y_{4},y_{5}\right\rangle \\
 & +16\left(y_{1}y_{3}\right)\left\langle x,y_{2},y_{4},y_{5}\right\rangle +16\left(y_{1}y_{4}\right)\left\langle x,y_{2},y_{3},y_{5}\right\rangle +16\left(y_{1}y_{5}\right)\left\langle x,y_{2},y_{3},y_{4}\right\rangle \\
 & +16\left(y_{2}y_{3}\right)\left\langle x,y_{1},y_{4},y_{5}\right\rangle +16\left(y_{2}y_{4}\right)\left\langle x,y_{1},y_{3},y_{5}\right\rangle +16\left(y_{2}y_{5}\right)\left\langle x,y_{1},y_{3},y_{4}\right\rangle \\
 & +16\left(y_{2}y_{5}\right)\left\langle x,y_{1},y_{3},y_{4}\right\rangle +16\left(y_{3}y_{4}\right)\left\langle x,y_{1},y_{2},y_{5}\right\rangle +16\left(y_{3}y_{5}\right)\left\langle x,y_{1},y_{2},y_{4}\right\rangle \\
 & +16\left(y_{4}y_{5}\right)\left\langle x,y_{1},y_{2},y_{3}\right\rangle .
\end{align*}

Where for any $a,b,c,d\in\mathbb{X}$ we note $\left\langle a,b,c,d\right\rangle =\left(ab\right)\left(cd\right)+\left(ac\right)\left(bd\right)+\left(ad\right)\left(bc\right)$. 

If we replace $x$ by $y_{6}$ in $\mathscr{L}_{x}^{5}\bigl(\left(x^{2}\right)^{3}\bigr)\left(x,y_{1},..,y_{5}\right)$
we get the 6-th order linearisation of $\left(x^{2}\right)^{3}$.
According to the result \emph{c}) of the above proposition, if
we set $y_{5}=x$ in $\frac{1}{2}\mathscr{L}_{x}^{5}\bigl(\left(x^{2}\right)^{3}\bigr)\left(x,y_{1},..,y_{5}\right)$
we get $\mathscr{L}_{x}^{4}\bigl(\left(x^{2}\right)^{3}\bigr)\left(x,y_{1},..,y_{4}\right)$,
similarly with $y_{5}=y_{4}=x$ in $\frac{1}{6}\mathscr{L}_{x}^{5}\bigl(\left(x^{2}\right)^{3}\bigr)\left(x,y_{1},..,y_{5}\right)$
we get $\mathscr{L}_{x}^{3}\bigl(\left(x^{2}\right)^{3}\bigr)\left(x,y_{1},y_{2},y_{3}\right)$,
with $y_{5}=y_{4}=y_{3}=x$ in $\frac{1}{24}\mathscr{L}_{x}^{5}\bigl(\left(x^{2}\right)^{3}\bigr)\left(x,y_{1},..,y_{5}\right)$
we get $\mathscr{L}_{x}^{2}\bigl(\left(x^{2}\right)^{3}\bigr)\left(x,y_{1},y_{2}\right)$
and finally if $y_{5}=y_{4}=y_{3}=y_{2}=x$ in $\frac{1}{120}\mathscr{L}_{x}^{5}\bigl(\left(x^{2}\right)^{3}\bigr)\left(x,y_{1},..,y_{5}\right)$
we get $\mathscr{L}_{x}^{1}\bigl(\left(x^{2}\right)^{3}\bigr)\left(x,y_{1}\right)$.
\end{example}

\medskip{}

Another way of calculating $p$-th order linearisations is to
use an analogue of the derivative operators (\cite{G-K-69},
\cite{Guzzo-00}, \cite{RV-20}, \cite{Zh-Sl-Sh-82}). To do
this, for any $x_{i}\in\mathbb{X}$ and $h\in\left(\Bbbk\left(\mathbb{X}\right),\cdot,\star\right)$,
we introduce the linear maps $\Delta_{x_{i},h}:\left(\Bbbk\left(\mathbb{X}\right),\cdot,\star\right)\rightarrow\left(\Bbbk\left(\mathbb{X}\right),\cdot,\star\right)$
defined by: 
\begin{align*}
\Delta_{x_{i},h}\left(x_{j}\right) & =\begin{cases}
0 & \text{if }x_{i}\neq x_{j},\\
h & \text{if }x_{i}=x_{j},
\end{cases}\\
\Delta_{x_{i},h}\left(u\cdot v\right) & =\Delta_{x_{i},h}\left(u\right)\cdot v+u\cdot\Delta_{x_{i},h}\left(v\right),\\
\Delta_{x_{i},h}\left(u\star v\right) & =\Delta_{x_{i},h}\left(u\right)\star v+u\star\Delta_{x_{i},h}\left(v\right),\quad\left(u,v\in\mathfrak{M}\left(\mathbb{X}\right)\right).
\end{align*}

\begin{lem}
For any $x_{1},\ldots,x_{n}\in\mathbb{X},$ for $y_{j},y_{k}\in\mathbb{X}\setminus\left\{ x_{1},\ldots,x_{n}\right\} $
and $w\in\mathfrak{M}\left(\mathbb{X}\right)$ we have
\[
\Delta_{x_{i},y_{j}}\Delta_{x_{i},y_{k}}\left(w\right)=\Delta_{x_{i},y_{k}}\Delta_{x_{i},y_{j}}\left(w\right).
\]
\end{lem}

\begin{proof}
By induction on the degree of the monomial $w$. Using the Kronecker
delta, for any $x_{q}\in\mathbb{X}$, $q\in N_{n}$, we have
$\Delta_{x_{i},y_{j}}\Delta_{x_{i},y_{k}}\left(x_{q}\right)=\delta_{iq}\Delta_{x_{i},y_{j}}\left(y_{k}\right)=0$
and $\Delta_{x_{i},y_{k}}\Delta_{x_{i},y_{j}}\left(x_{q}\right)=\delta_{iq}\Delta_{x_{i},y_{k}}\left(y_{j}\right)=0$
because $y_{j},y_{k}\neq x_{i}$.

Suppose the result true for all monomials of degree $\leq n$.
Let $w$ be a monomial of degree $n+1$, we have $w=u\cdot v$
or $w=u\star v$.
\begin{align*}
\Delta_{x_{i},y_{j}}\Delta_{x_{i},y_{k}}\left(uv\right) & =\Delta_{x_{i},y_{j}}\left(\Delta_{x_{i},y_{k}}\left(u\right)v+u\Delta_{x_{i},y_{k}}\left(v\right)\right)\\
 & =\left(\Delta_{x_{i},y_{j}}\Delta_{x_{i},y_{k}}\left(u\right)\right)v+\Delta_{x_{i},y_{k}}\left(u\right)\Delta_{x_{i},y_{j}}\left(v\right)+\Delta_{x_{i},y_{j}}\left(u\right)\Delta_{x_{i},y_{k}}\left(v\right)\\
 & \qquad+u\left(\Delta_{x_{i},y_{j}}\Delta_{x_{i},y_{k}}\left(v\right)\right)
\end{align*}
from this, with the induction hypothesis, it follows that
\begin{align*}
\Delta_{x_{i},y_{j}}\Delta_{x_{i},y_{k}}\left(uv\right) & =\left(\Delta_{x_{i},y_{k}}\Delta_{x_{i},y_{j}}\left(u\right)\right)v+\Delta_{x_{i},y_{k}}\left(u\right)\Delta_{x_{i},y_{j}}\left(v\right)+\Delta_{x_{i},y_{j}}\left(u\right)\Delta_{x_{i},y_{k}}\left(v\right)\\
 & \qquad+u\left(\Delta_{x_{i},y_{k}}\Delta_{x_{i},y_{j}}\left(v\right)\right)\\
 & =\Delta_{x_{i},y_{k}}\Delta_{x_{i},y_{j}}\left(uv\right).
\end{align*}
 
\end{proof}
To simplify the notation, we use $\Delta_{i,k}$ to denote $\Delta_{x_{i},y_{y}}$.
With this notation and this result we get.
\begin{prop}
\label{prop:Lin_Deriv}Given $f\left(x_{1},\ldots,x_{n}\right)\in\left(\Bbbk\left(\mathbb{X}\right),\cdot,\star\right)$,
$f=\sum_{k\geq1}\alpha_{k}w_{k}$, where $w_{k}\in\left(\mathfrak{M}\left(\mathbb{X}\right),\cdot,\star\right)$,
the p-th order linearisation of $f$ on $x_{i}$ is obtained
by
\begin{align*}
\mathscr{L}_{x_{i}}^{p}\left(f\right)\left(x_{1},\ldots,x_{n},y_{1},\ldots,y_{p}\right) & =\Delta_{i,1}\cdots\Delta_{i,p}\left(f\right)\left(x_{1},\ldots,x_{n}\right)\\
 & =\sum_{k\geq1}\alpha_{k}\Delta_{i,1}\cdots\Delta_{i,p}\left(w_{k}\right)\left(x_{1},\ldots,x_{n}\right).
\end{align*}
\end{prop}

\begin{proof}
It has been shown in \cite{RV-20} (proposition 20) that the
first linearisation on $x_{i}$ of a polynomial $f\left(x_{1},\ldots,x_{n}\right)$
is given by
\[
\mathscr{L}_{x_{i}}^{1}\left(f\right)\left(x_{1},..,x_{n},y_{1}\right)=\Delta_{i,1}\left(f\right)\left(x_{1},..,x_{n}\right)=\sum_{k\geq1}\alpha_{k}\Delta_{i,1}\left(w_{k}\right)\left(x_{1},..,x_{n}\right).
\]
Finally, we get the desired result by applying this proposition
recursively to the linearisations of successive orders of $f$
on $x_{i}$.
\end{proof}
From the above proposition we get immediately the following result
\begin{cor}
\label{cor:Lp=00003DDelta*L(p-1)}Let $f\left(x_{1},\ldots,x_{n}\right)\in\left(\Bbbk\left(\mathbb{X}\right),\cdot,\star\right)$
such that $\left|f\right|_{x_{i}}\geq2$ for a given $i\in N_{n}$,
we have 
\[
\mathscr{L}_{x_{i}}^{p}\left(f\right)\left(x_{1},\ldots,x_{n},y_{1},\ldots,y_{p}\right)=\Delta_{i,p}\,\mathscr{L}_{x_{i}}^{p-1}\left(f\right)\left(x_{1},\ldots,x_{n},y_{1},\ldots,y_{p-1}\right).
\]
\end{cor}

\medskip{}

\begin{cor}
Let $f\left(x_{1},\ldots,x_{n}\right)\in\left(\Bbbk\left(\mathbb{X}\right),\cdot,\star\right)$
such that $\left|f\right|_{x_{i}}\geq2$ for a given $i\in N_{n}$
and for any $1\leq k<p$ we have 
\[
\mathscr{L}_{x_{i}}^{p}\left(f\right)\left(x_{1},\ldots,x_{n},y_{1},\ldots,y_{p}\right)=\mathscr{L}_{x_{i}}^{p-k}\biggl(\mathscr{L}_{x_{i}}^{k}\left(f\right)\left(x_{1},\ldots,x_{n},y_{1},\ldots,y_{k}\right)\biggr)\left(x_{1},\ldots,x_{n},y_{1},\ldots,y_{p}\right).
\]
\end{cor}

\begin{proof}
This is a direct consequence of
\[
\mathscr{L}_{x_{i}}^{p}\left(f\right)\left(x_{1},\ldots,x_{n},y_{1},\ldots,y_{p}\right)=\prod_{j=1}^{p-k}\Delta_{i,j}\left(\prod_{j=p-k+1}^{p}\Delta_{i,j}\left(f\right)\left(x_{1},\ldots,x_{n}\right)\right)
\]
\end{proof}
It follows also immediately from the result \emph{f}) of propositions
\ref{prop:Prop_of_L^p} and \ref{prop:Lin_Deriv}.
\begin{cor}
\label{cor:Lp(fxg)} Let $\mathfrak{P}\left(N_{p}\right)$ be
the power set of $N_{p}$. For any $f\left(x_{j}\right)_{j\in N_{n}},g\left(x_{j}\right)_{j\in N_{n}}\in\left(\Bbbk\left(\mathbb{X}\right),\cdot,\star\right)$
and any $i\in N_{n}$, we have 
\[
\mathscr{L}_{x_{i}}^{p}\left(f\times g\right)\left(x_{j},y_{k}\right)_{\begin{subarray}{c}
j\in N_{n}\\
k\in N_{p}
\end{subarray}}=\sum_{P\in\mathfrak{P}\left(N_{p}\right)}\Bigl(\prod_{k\in P}\Delta_{i,k}\Bigr)\left(f\right)\left(x_{j}\right)_{j\in N_{n}}\times\Bigl(\prod_{k\in N_{p}\setminus P}\Delta_{i,k}\Bigr)\left(g\right)\left(x_{j}\right)_{j\in N_{n}}.
\]
\end{cor}

\section{Peirce polynomials - Peirce-evanescent identities.}

According to the proposition \ref{prop:Lin=000026Identity},
if a $\Bbbk$-algebra $A$ verifies an identity $f\left(x_{1},\ldots,x_{n}\right)\in\left(\Bbbk\left(\mathbb{X}\right),\cdot,\star\right)$,
then each $p$-th order linearisation of $f$ on $x_{i}$ is
an identity verified by $A$, it follows that for any substitution
map $\varrho:\mathbb{X}\rightarrow A$ we have $\widehat{\varrho}\left(\mathscr{L}_{x_{i}}^{p}\left(f\right)\right)=0$,
more precisely
\begin{prop}
Let $A$ be a $\Bbbk$-algebra and let $f\left(x_{1},\ldots,x_{n}\right)\in\left(\Bbbk\left(\mathbb{X}\right),\cdot,\star\right)$
be a homogeneous polynomial such that $f=\sum_{q\geq1}\alpha_{q}w_{q}+\sum_{r\geq1}\beta_{r}u_{r}\star v_{r}$
where $\alpha_{k},\beta_{l}\in\Bbbk$ and $w_{q},u_{r},v_{r}\in\mathfrak{M}\left(\mathbb{X}\right)$
with $\left|w_{r}\right|_{x_{i}}=\left|u_{r}\star v_{r}\right|_{x_{i}}=\left|f\right|_{x_{i}}$
for all $i\in N_{n}$. Then for any integer $i\in N_{n}$ and
any map $\varrho:\mathbb{X}\rightarrow A$ we have: 
\begin{equation}
\widehat{\varrho}\left(\mathscr{L}_{x_{i}}^{p}\left(f\right)\right)=\sum_{q\geq1}\alpha_{q}\,\widehat{\varrho}\,\Delta_{i,1}\cdots\Delta_{i,p}\left(w_{q}\right)+\sum_{r\geq1}\beta_{r}\,\widehat{\varrho}\,\Delta_{i,1}\cdots\Delta_{i,p}\left(u_{r}\star v_{r}\right),\label{eq:rho_L^p}
\end{equation}
furthermore, for all $q\geq1$ we have
\begin{align}
\widehat{\varrho}\,\prod_{k=1}^{p}\Delta_{i,k}\left(u_{q}\star v_{q}\right) & =\Bigl(\prod_{j=1,j\neq i}^{n}\omega\left(\varrho\left(x_{j}\right)\right)^{d_{q,j}}\Bigr)\label{eq:rho_Delta_u*v}\\
 & \times\sum_{P\in\mathfrak{P}(N_{p});\left|P\right|\leq d_{q,i}}\Bigl[\frac{d_{q,i}!}{\left(d_{q,i}-\left|P\right|\right)!}\Bigl(\prod_{k\in P}\omega\left(\varrho\left(y_{k}\right)\right)\Bigr)\omega\left(\varrho\left(x_{i}\right)\right)^{d_{q,i}-\left|P\right|}\nonumber \\
 & \hspace*{2cm}\times\widehat{\varrho}\,\Bigl(\prod_{k\in N_{p}\setminus P}\Delta_{i,k}\Bigr)\left(v_{q}\right)\Bigr],\nonumber 
\end{align}
where for all $k\in N_{p}$ we note $d_{q,k}=\bigl|u_{q}\bigr|{}_{x_{k}}$
and $\bigl|P\bigr|$ denote the cardinal of the set $P$.
\end{prop}

\begin{proof}
According to the proposition \ref{prop:Lin_Deriv} and by linearity
of $\widehat{\varrho}$ we get (\ref{eq:rho_L^p}).

For (\ref{eq:rho_Delta_u*v}), by definition of the maps $\Delta_{i,j}$
we have
\begin{align*}
\Delta_{i,1}\cdots\Delta_{i,p}\left(u_{q}\star v_{q}\right) & =\sum_{P\in\mathfrak{P}(N_{p})}\Bigl(\prod_{k\in P}\Delta_{i,k}\Bigr)\bigl(u_{q}\bigr)\star\Bigl(\prod_{k\in N_{p}\setminus P}\Delta_{i,k}\Bigr)\bigl(v_{q}\bigr),
\end{align*}
but from the proposition (\ref{prop:Lin_Deriv}) and the result
c) of the proposition (\ref{prop:Prop_of_L^p}), for each $P\in\mathfrak{P}(N_{p})$,
we have 
\[
\Bigl(\prod_{k\in P}\Delta_{i,k}\Bigr)u_{q}=\mathscr{L}_{x_{i}}^{\left|P\right|}\left(x_{1},\ldots,x_{n},y_{j}\right)_{j\in P}=0,\text{ if }\left|P\right|>\left|u_{q}\right|_{x_{i}}.
\]

Therefore, using the notation introduced in the statement of
the proposition and the definition of the maps $\widehat{\varrho}$,
we have
\begin{align*}
\widehat{\varrho}\,\Delta_{i,1}\cdots\Delta_{i,p}\left(u_{q}\star v_{q}\right) & =\sum_{P\in\mathfrak{P}(N_{p});\left|P\right|\leq d_{q,i}}\omega\biggl(\widehat{\varrho}\Bigl(\prod_{k\in P}\Delta_{i,k}\Bigr)\bigl(u_{q}\bigr)\biggr)\:\widehat{\varrho}\Bigl(\prod_{k\in N_{p}\setminus P}\Delta_{i,k}\Bigr)\bigl(v_{q}\bigr).
\end{align*}

Given $u\left(x_{1},\ldots,x_{n}\right)\in\mathfrak{M}\left(\mathbb{X}\right)$
a monomial of degree $d_{i}$ on $x_{i}$, let $P\in\mathfrak{P}(N_{p})$,
$P=\left\{ k_{1},\ldots,k_{m}\right\} $ be a set such that $m\leq d_{i}$.
The polynomial $\Delta_{i,k_{1}}\left(u\right)$ is the sum of
$d_{i}$ monomials of degree $d_{i}-1$, after $\Delta_{i,k_{2}}\Delta_{i,k_{1}}\left(u\right)$
is sum of $d_{i}\left(d_{i}-1\right)$ monomials of degree $d_{i}-2$,
by repeating this line of reasoning we get that $\left(\prod_{k\in P}\Delta_{i,k}\right)\left(u\right)$
is the sum of $d_{i}\left(d_{i}-1\right)\cdots\left(d_{i}-m+1\right)=\frac{\left(d_{i}\right)!}{\left(d_{i}-m\right)!}$
monomials of degree $d_{i}-m$. It follows from this that
\begin{align*}
\omega\biggl(\widehat{\varrho}\,\Bigl(\prod_{k\in P}\Delta_{i,k}\Bigr)\bigl(u\bigr)\biggr) & =\frac{d_{i}!}{\left(d_{i}-\left|P\right|\right)!}\Bigl(\prod_{k\in P}\omega\left(\varrho\left(y_{k}\right)\right)\Bigr)\omega\left(\varrho\left(x_{i}\right)\right)^{d_{i}-\left|P\right|},
\end{align*}
 which concludes the proof.
\end{proof}
\medskip{}

An element $e$ of a $\Bbbk$-algebra $A$ is an idempotent if
$e\neq0$ and $e^{2}=e$. If the algebra $A$ has a weight function
$\omega$, from $e^{2}=e$ we deduce that $\omega\left(e\right)\left(\omega\left(e\right)-1\right)=0$
thus $\omega\left(e\right)=0$ or $1$. In what follows, where
$A$ is a baric algebra admitting an idempotent $e$, we shall
always assume that $\omega\left(e\right)=1$.

Given $A$ a $\Bbbk$-algebra verifying a homogeneous polynomial
identity $f\left(x_{1},\ldots,x_{n}\right)\in\left(\Bbbk\left(\mathbb{X}\right),\cdot,\star\right)$,
for any $a_{1},\ldots,a_{p}\in A\setminus\left\{ e\right\} $
we define the substitution map $\varrho_{\left(e,a_{1},\ldots a_{p}\right)}$
by
\begin{align*}
\varrho_{\left(e,a_{1},\ldots,a_{p}\right)} & :\mathbb{X}\rightarrow A,\\
\varrho_{\left(e,a_{1},\ldots,a_{p}\right)}\left(x_{i}\right) & =e,\text{ if }i\in N_{n},\\
\varrho_{\left(e,a_{1},\ldots,a_{p}\right)}\left(x_{n+j}\right) & =a_{j},\text{ if }j\in N_{p}.
\end{align*}

In particular for a baric $\Bbbk$-algebra $\left(A,\omega\right)$
admitting an idempotent $e$ such that $\omega\left(e\right)=1$,
we have $A=\Bbbk e\oplus\ker\omega$. Therefore, if we take $a_{1},\ldots,a_{p}\in\ker\omega$,
according to (\ref{eq:rh=0000F4-rho}), for any $u,v\in\mathfrak{M}\left(\mathcal{\mathbb{X}}\right)$
we have $\widehat{\varrho}_{\left(e,a_{1},\ldots,a_{p}\right)}\left(u\star v\right)=\omega\left(\widehat{\varrho}_{\left(e,a_{1},\ldots,a_{p}\right)}\left(u\right)\right)\widehat{\varrho}_{\left(e,a_{1},\ldots,a_{p}\right)}\left(v\right)$
with
\begin{align*}
\omega\widehat{\varrho}_{\left(e,a_{1},\ldots,a_{p}\right)}\left(u\right) & =\begin{cases}
1 & \text{ if }\left|u\right|_{x_{n+j}}=0,\forall j\in N_{p}\\
0 & \text{ otherwise}.
\end{cases}
\end{align*}
Indeed, if $\left|u\right|_{x_{n+j}}=0$ for all $j\in N_{p}$
we have $\widehat{\varrho}_{\left(e,a_{1},\ldots a_{p}\right)}\left(u\right)=u\left(e,\ldots e\right)=e$,
otherwise let $E=\left\{ j\in N_{p};\left|u\right|_{x_{n+j}}\neq0\right\} $
thus we have $\omega\widehat{\varrho}_{\left(e,a_{1},\ldots,a_{p}\right)}\left(u\right)=\prod_{i=1}^{n}\omega\left(e\right)\times\prod_{j\in E}\omega\left(a_{j}\right)=0$
because $E\neq\textrm{Ø}$. 

In that case, applying in (\ref{eq:rho_Delta_u*v}) the map $\varrho_{\left(e,a_{1},\ldots a_{p}\right)}$
defined for any $a_{1},\ldots,a_{p}\in\ker\omega$, (\ref{eq:rho_L^p})
becomes 
\begin{equation}
\widehat{\varrho}_{\left(e,a_{1},..,a_{p}\right)}\mathscr{L}_{x_{i}}^{p}\left(f\right)=\sum_{q\geq1}\alpha_{q}\widehat{\varrho}_{\left(e,a_{1},..,a_{p}\right)}\Delta_{i,p}\cdots\Delta_{i,1}\left(w_{q}\right)+\sum_{r\geq1}\beta_{r}\widehat{\varrho}_{\left(e,a_{1},..,a_{p}\right)}\Delta_{i,p}\cdots\Delta_{i,1}\left(v_{r}\right).\label{eq:rho(e,ai)_ai_ds_kerw}
\end{equation}

It follows that in the case of baric algebras we have
\begin{prop}
\label{prop:Peirce baric}Let $\left(A,\omega\right)$ be a baric
$\Bbbk$-algebra admitting an idempotent $e$ of weight 1 and
let $f\in\Bbbk\left(\mathcal{\mathbb{X}}\right)$. For a homogenisation
$f^{*}$ of $f$ we have
\[
\widehat{\varrho}_{\left(e,a_{1},\ldots,a_{p}\right)}\mathscr{L}_{x_{i}}^{p}\left(f^{*}\right)=\widehat{\varrho}_{\left(e,a_{1},\ldots,a_{p}\right)}\Delta_{i,p}\cdots\Delta_{i,1}\left(f\right),\quad\left(a_{1},\ldots,a_{p}\in\ker\omega\right).
\]
\end{prop}

\begin{defn}
Let $A$ be $\Bbbk$-algebra admitting an idempotent $e$ and
verifying a homogeneous polynomial identity $f\left(x_{1},\ldots,x_{n}\right)\in\left(\Bbbk\left(\mathbb{X}\right),\cdot,\star\right)$. 

A \emph{$p$-th order Peirce polynomial} of $f$ on $x_{i}$,
is the polynomial of the lowest degree on $x_{i}$, denoted by
$\mathscr{P}_{x_{i}}^{p}\left(f\right)$, verifying 
\[
\widehat{\varrho}_{\left(e,a_{1},\ldots a_{p}\right)}\mathscr{P}_{x_{i}}^{p}\left(f\right)=\widehat{\varrho}_{\left(e,a_{1},\ldots a_{p}\right)}\mathscr{L}_{x_{i}}^{p}\left(f\right).
\]

The polynomial $f$ is said a\emph{ Peirce-evanescent of order
$p$,} if $f\neq0$ and $p\geq1$ is the greatest integer such
that for all $i\in N_{n}$ the $p$-th order Peirce polynomials
$\mathscr{P}_{x_{i}}^{p}\left(f\right)$ are the null polynomial.

The polynomial $f$ is a \emph{$p$-th order Peirce-evanescent
identity} (or an evanescent identity of order $p$) of $A$ if
$f$ is $p$-th order Peirce-evanescent.
\end{defn}

\begin{rem}
According to the result \emph{e}) of the proposition \ref{prop:Prop_of_L^p},
if $f\left(x_{1},\ldots,x_{n}\right)\in\left(\Bbbk\left(\mathbb{X}\right),\cdot,\star\right)$
is a \emph{$p$}-th order Peirce-evanescent polynomial, then
we have $\mathscr{P}_{x_{i}}^{k}\left(f\right)=0$ for all $k\leq p$
and $i\in N_{n}$.
\end{rem}

\begin{example}
With $\mathbb{X}=\left\{ x,y\right\} $. Polynomial $f\left(x\right)=x^{4}-x^{2}x^{2}$
defines the variety of power associative algebra. We have
\[
\mathscr{L}_{x}^{1}\left(f\right)\left(x,y\right)=2x\left(x\left(xy\right)\right)+x\left(x^{2}y\right)+x^{3}y-4x^{2}\left(xy\right)
\]
 therefore, the first order Peirce polynomial of $f$ is 
\[
\mathscr{P}_{x}^{1}\left(f\right)\left(x,y\right)=2x\left(x\left(xy\right)\right)-3x\left(xy\right)+xy.
\]

Polynomial $g\left(x\right)=x^{2}x^{2}-\left(x\star x\right)\star x^{2}$
defines a Bernstein algebra, which is baric. The first linearisation
of $g$ is 
\[
\mathscr{L}_{x}^{1}\left(g\right)\left(x,y_{1}\right)=4x^{2}\left(xy_{1}\right)-2\left(x\star y\right)\star x^{2}-2\left(x\star x\right)\star\left(xy\right),
\]
 thus, according to the proposition \ref{prop:Peirce baric},
the first order Peirce polynomial of $g$ is
\[
\mathscr{P}_{x}^{1}\left(g\right)\left(x,y_{1}\right)=4x\left(xy_{1}\right)-2xy
\]
\end{example}

\begin{prop}
Let $\text{\textsf{Ev}}^{\,p}\left(\mathbb{X}\right)$ be the
subset of $\left(\Bbbk\left(\mathbb{X}\right),\cdot,\star\right)$
whose elements are $p$-th order evanescent polynomials. The
set $\text{\textsf{Ev}}^{\,p}\left(\mathbb{X}\right)$ is an
ideal of $\left(\Bbbk\left(\mathbb{X}\right),\cdot,\star\right)$.
\end{prop}

\begin{proof}
It is immediate that $\text{\textsf{Ev}}^{\,p}\left(\mathbb{X}\right)$
is a linear subspace of $\left(\Bbbk\left(\mathbb{X}\right),\cdot,\star\right)$.
That $\text{\textsf{Ev}}^{1}\left(\mathbb{X}\right)$ is an ideal
has been proved in \cite{RV-20}. Now we assume that $p\geq2$.
Let $f\left(x_{1},\ldots x_{n}\right)\in\left(\Bbbk\left(\mathbb{X}\right),\cdot,\star\right)$
be an identity satisfied by an algebra $A$. If for any $i\in N_{n}$
the polynomial $\mathscr{P}_{x_{i}}^{p}\left(f\right)$ is a
nul, we have $\widehat{\varrho}_{\left(e,a_{1},\ldots a_{p}\right)}\mathscr{L}_{x_{i}}^{p}\left(f\right)=0$
for any $a_{1},\ldots,a_{n}\in A$. But according to the result
\emph{e}) of proposition \ref{prop:Prop_of_L^p}, we have $\widehat{\varrho}_{\left(e,a_{1},\ldots a_{p}\right)}\mathscr{L}_{x_{i}}^{k}\left(f\right)=0$
for all $k\in N_{p}$, then for any $g\in\left(\Bbbk\left(\mathbb{X}\right),\cdot,\star\right)$
, it follows from (\ref{eq:rho(e,ai)_Lp(fxg)}) that
\begin{align*}
\widehat{\varrho}_{\left(e,a_{1},\ldots a_{p}\right)}\mathscr{L}_{x_{i}}^{p}\left(f\times g\right)\left(x_{j},y_{k}\right)_{\begin{subarray}{c}
j\in N_{n}\\
k\in N_{p}
\end{subarray}} & =\widehat{\varrho}_{\left(e,a_{1},\ldots a_{p}\right)}\left(\mathscr{L}_{x_{i}}^{0}\left(f\right)\left(x_{1},\ldots,x_{n}\right)+\mathscr{L}_{x_{i}}^{0}\left(g\right)\left(x_{1},\ldots,x_{n}\right)\right)\\
 & =f\left(e,\ldots,e\right)+g\left(e,\ldots,e\right).
\end{align*}

But, for any $u\left(x_{1},\ldots,x_{n}\right)\in\mathfrak{M}\left(\mathbb{X}\right)$
we have $u\left(e,\ldots,e\right)=e$ and so, according to the
proposition \ref{prop:sum_coeff_id}, f we get $f\left(e,\ldots,e\right)=g\left(e,\ldots,e\right)=0$,
which proves that $\mathscr{P}_{x_{i}}^{p+q}\left(f\times g\right)=0$.
\end{proof}
The following theorem generalises the theorem given in \cite{FT-26}
for univariate polynomials to multivariate polynomials.
\begin{thm}
\label{thm:Peirce(fxg)} For each integer $p\geq1$, there is
a unique $\Bbbk$-linear map 
\[
\mathscr{P}^{p}:\left(\Bbbk\left(\mathbb{X}\right),\cdot,\star\right)\rightarrow\prod_{r\geq1}\left(\Bbbk\left(\mathbb{X}\right),\cdot,\star\right),\;\mathscr{P}^{p}\left(f\right)=\left(\mathscr{P}_{x_{r}}^{p}\left(f\right)\right)_{r\geq1}
\]
defined for any $f,g\in\Bbbk\left(\mathbb{X}\right)$, by 
\begin{align*}
\begin{alignedat}{1}i)\hspace{15mm} & \mathscr{P}_{x_{i}}^{p}\left(f\right)\left(x_{j},y_{k}\right)_{\begin{subarray}{c}
j\in N_{n}\\
k\in N_{p}
\end{subarray}}\end{alignedat}
 & =0\text{ if }j\neq i,\\
\begin{alignedat}{1}ii)\hspace{15mm} & \mathscr{P}_{x_{i}}^{p}\left(f\right)\left(x_{j},y_{k}\right)_{\begin{subarray}{c}
j\in N_{n}\\
k\in N_{p}
\end{subarray}}\end{alignedat}
 & =\begin{cases}
x_{i} & \text{if }p=0\\
y_{1} & \text{if }p=1\\
0 & \text{if }p\geq2,
\end{cases}\\
\begin{alignedat}{1}iii)\hspace{8mm} & \mathscr{P}_{x_{i}}^{p}\left(f\times g\right)\left(x_{j},y_{k}\right)_{\begin{subarray}{c}
j\in N_{n}\\
k\in N_{p}
\end{subarray}}\end{alignedat}
 & =\sum_{P\in\mathfrak{P}\left(N_{p}\right)}\mathscr{P}_{x_{i}}^{\left|P\right|}\left(f\right)\left(x_{j},y_{k}\right)_{\begin{subarray}{c}
j\in N_{n}\\
k\in P
\end{subarray}}\times\mathscr{P}_{x_{i}}^{p-\left|P\right|}\left(g\right)\left(x_{j},y_{k}\right)_{\begin{subarray}{c}
j\in N_{n}\\
k\in N_{p}\setminus P
\end{subarray}}.
\end{align*}
\end{thm}

\begin{proof}
Results \emph{i}) and \emph{ii}) arise from the definition of
the maps $\mathscr{L}_{x_{i}}^{q}$ and $\mathscr{P}_{x_{i}}^{q}$,
result \emph{iii}) is a consequence of the result \emph{f}) in
the proposition \ref{prop:Prop_of_L^p},we have
\begin{align}
\widehat{\varrho}_{\left(e,a_{1},\ldots a_{p}\right)}\mathscr{L}_{x_{i}}^{p}\left(f\times g\right)\left(x_{j},y_{k}\right)_{\begin{subarray}{c}
j\in N_{n}\\
k\in N_{p}
\end{subarray}} & =\sum_{P\in\mathfrak{P}\left(N_{p}\right)}\widehat{\varrho}_{\left(e,a_{1},\ldots a_{p}\right)}\mathscr{L}_{x_{i}}^{\left|P\right|}\left(f\right)\left(x_{j},y_{k}\right)_{\begin{subarray}{c}
j\in N_{n}\\
k\in P
\end{subarray}}\label{eq:rho(e,ai)_Lp(fxg)}\\
 & \hspace{2cm}\times\widehat{\varrho}_{\left(e,a_{1},\ldots a_{p}\right)}\mathscr{L}_{x_{i}}^{p-\left|P\right|}\left(g\right)\left(x_{j},y_{k}\right)_{\begin{subarray}{c}
j\in N_{n}\\
k\in N_{p}\setminus P
\end{subarray}}\nonumber 
\end{align}
from which the result follows by definition of Peirce polynomials.
\end{proof}
In what follows we denote by $\mathfrak{S}_{p}$ the symmetric
group of degree $p$, and for any $x\in\mathbb{X}$ by $L_{x}:\Bbbk\left(\mathbb{X}\right)\rightarrow\Bbbk\left(\mathbb{X}\right)$,
$L_{x}\left(f\right)=x\cdot f$.
\begin{prop}
Given an integer $p\geq2$. For any $x_{i}\in\mathbb{X}$ and
any integers $m$ such that $p\leq m$ we have 
\begin{align}
\mathscr{P}_{x_{i}}^{p}\left(x_{i}^{m}\right)\left(x_{i},y_{k}\right)_{k\in N_{p}} & =\sum_{\sigma\in\mathfrak{S}_{p}}\biggl(\sum_{\left(j_{s}\right)\in J_{p,m-p}}2\stackrel[r=1]{p-1}{\bigcirc}\bigl(L_{x_{i}}^{j_{r}}\circ L_{y_{\sigma\left(r\right)}}\bigr)\circ L_{x_{i}}^{j_{p}}\bigl(y_{\sigma\left(p\right)}\bigr)\nonumber \\
 & \qquad+\sum_{k=1}^{m-p-1}\sum_{\left(j_{s}\right)\in J_{p,k}}\stackrel[r=1]{p-1}{\bigcirc}\bigl(L_{x_{i}}^{j_{r}}\circ L_{y_{\sigma\left(r\right)}}\bigr)\circ L_{x_{i}}^{j_{p}}\bigl(y_{\sigma\left(p\right)}\bigr)\biggr),\label{eq:P^p(x^m)}
\end{align}
where $J_{p,k}=\left\{ \left(j_{s}\right)_{1\leq s\leq p};j_{s}\in\mathbb{N},\sum_{s=1}^{p}j_{s}=k\right\} $,
for any $k\in\mathbb{N}$. 
\end{prop}

\begin{proof}
This can be shown by induction on $m\geq p$. For any $p\geq2$,
we have
\[
\mathscr{L}_{x_{i}}^{p}\left(x_{i}^{p}\right)\left(x_{i},y_{1},\ldots,y_{p}\right)=\sum_{\sigma\in\mathfrak{S}_{p}}2\stackrel[r=1]{p-1}{\bigcirc}\bigl(L_{y_{\sigma\left(r\right)}}\bigr)\bigl(y_{\sigma\left(p\right)}\bigr).
\]

Indeed, $\mathscr{L}_{x_{i}}^{2}\left(x_{i}^{2}\right)\left(x_{i},y_{1},y_{2}\right)=2y_{1}y_{2}$.
If this claim is true for an integer $p\geq1$, we have according
to the results \emph{c}) and \emph{f}) in the proposition \ref{prop:Prop_of_L^p}
\begin{align*}
\mathscr{L}_{x_{i}}^{p+1}\left(x_{i}^{p+1}\right)\left(x_{i},y_{k}\right)_{k\in N_{p+1}} & =\mathscr{L}_{x_{i}}^{p+1}\left(x_{i}\cdot x_{i}^{p}\right)\left(x_{i},y_{k}\right)_{k\in N_{p+1}}\\
 & =\mathscr{L}_{x_{i}}^{0}\left(x_{i}\right)\left(x_{i},y_{k}\right)_{k\in\textrm{Ø}}\mathscr{L}_{x_{i}}^{p+1}\left(x_{i}^{p}\right)\left(x_{i},y_{k}\right)_{k\in N_{p+1}}\\
 & \qquad+\sum_{s\in N_{p+1}}\mathscr{L}_{x_{i}}^{1}\left(x_{i}\right)\left(x_{i},y_{s}\right)\mathscr{L}_{x_{i}}^{p}\left(x_{i}^{p}\right)\left(x_{i},y_{k}\right)_{k\in N_{p+1}\setminus\left\{ s\right\} }\\
 & =\sum_{s\in N_{p+1}}y_{s}\mathscr{L}_{x_{i}}^{p}\left(x_{i}^{p}\right)\left(x_{i},y_{k}\right)_{k\in N_{p+1}\setminus\left\{ s\right\} }\\
 & =\sum_{s\in N_{p+1}}\sum_{\sigma\in\mathfrak{S}\left(N_{p+1}\setminus\left\{ s\right\} \right)}2L_{y_{s}}\circ\stackrel[r=1]{p-1}{\bigcirc}\bigl(L_{y_{\sigma\left(r\right)}}\bigr)\bigl(y_{\sigma\left(p\right)}\bigr).
\end{align*}

The sets $\bigcup_{s\in N_{p+1}}\left\{ k\right\} \times\mathfrak{S}\left(N_{p+1}\setminus\left\{ s\right\} \right)$
and $\mathfrak{S}_{p+1}$ being equipotent, it follows that 
\[
\sum_{s\in N_{p+1}}\sum_{\sigma\in\mathfrak{S}\left(N_{p+1}\setminus\left\{ s\right\} \right)}2L_{y_{s}}\circ\stackrel[r=1]{p-1}{\bigcirc}\bigl(L_{y_{\sigma\left(r\right)}}\bigr)\bigl(y_{\sigma\left(p\right)}\bigr)=\sum_{\sigma\in\mathfrak{S}_{p+1}}2\stackrel[r=1]{p}{\bigcirc}\bigl(L_{y_{\sigma\left(r\right)}}\bigr)\bigl(y_{\sigma\left(p+1\right)}\bigr)
\]
and after applying the substitution morphism $\varrho_{\left(e,a_{1},\ldots,a_{P}\right)}$,
we get
\[
\mathscr{P}_{x_{i}}^{p+1}\left(x_{i}^{p+1}\right)\left(x_{i},y_{1},\ldots,y_{p+1}\right)=\sum_{\sigma\in\mathfrak{S}_{p+1}}2\stackrel[r=1]{p}{\bigcirc}\bigl(L_{y_{\sigma\left(r\right)}}\bigr)\bigl(y_{\sigma\left(p+1\right)}\bigr),
\]
 which implies (\ref{eq:P^p(x^m)}), for $m=p$. 

If this relation is true for all integers up to $m\geq p$, according
to the theorem \ref{thm:Peirce(fxg)}, we have 
\begin{align*}
\mathscr{P}_{x_{i}}^{p}\left(x_{i}^{m+1}\right)\left(x_{i},y_{1},\ldots,y_{p}\right) & =\mathscr{P}_{x_{i}}^{p}\left(x_{i}\cdot x_{i}^{m}\right)\left(x_{i},y_{1},\ldots,y_{p}\right)\\
 & =\mathscr{P}_{x_{i}}^{0}\left(x_{i}\right)\left(x_{i}\right)\times\mathscr{P}_{x_{i}}^{p}\left(x_{i}^{m}\right)\left(x_{i},y_{k}\right)_{k\in N_{p}}\\
 & +\sum_{s=1}^{p}\mathscr{P}_{x_{i}}^{1}\left(x_{i}\right)\left(x_{i},y_{s}\right)\times\mathscr{P}_{x_{i}}^{p-1}\left(x_{i}^{m}\right)\left(x_{i},y_{k}\right)_{k\in N_{p}\setminus\left\{ s\right\} }.
\end{align*}

On the one hand, we have
\begin{align*}
\mathscr{P}_{x_{i}}^{0}\left(x_{i}\right)\left(x_{i}\right)\times\mathscr{P}_{x_{i}}^{p}\left(x_{i}^{m}\right)\left(x_{i},y_{k}\right)_{k\in N_{p}} & =x_{i}\mathscr{P}_{x_{i}}^{p}\left(x_{i}^{m}\right)\left(x_{i},y_{k}\right)_{k\in N_{p}}\\
 & =\sum_{\sigma\in\mathfrak{S}_{p}}\biggl(\sum_{\left(j_{s}\right)\in K_{p,m-p}}2\stackrel[r=1]{p-1}{\bigcirc}\bigl(L_{x_{i}}^{j_{r}}\circ L_{y_{\sigma\left(r\right)}}\bigr)\circ L_{x_{i}}^{j_{p}}\bigl(y_{\sigma\left(p\right)}\bigr)\\
 & \quad+\sum_{k=1}^{m-p-1}\sum_{\left(j_{s}\right)\in K_{p,k}}\stackrel[r=2]{p-1}{\bigcirc}\bigl(L_{x_{i}}^{j_{r}}\circ L_{y_{\sigma\left(r\right)}}\bigr)\circ L_{x_{i}}^{j_{p}}\bigl(y_{\sigma\left(p\right)}\bigr)\biggr)
\end{align*}
where we have set $K_{p,k}=\left(\left(j_{s}\right)\in J_{p,k};j_{1}\geq1\right)$. 

On the other hand, we get 
\begin{align*}
\sum_{s=1}^{p}\mathscr{P}_{x_{i}}^{1}\left(x_{i}\right)\left(x_{i},y_{s}\right)\times\mathscr{P}_{x_{i}}^{p-1}\left(x_{i}^{m}\right)\left(x_{i},y_{k}\right)_{k\in N_{p}\setminus\left\{ s\right\} }\hspace*{6cm}\\
=\sum_{s=1}^{p}y_{s}\mathscr{P}_{x_{i}}^{p-1}\left(x_{i}^{m}\right)\left(x_{i},y_{k}\right)_{k\in N_{p}\setminus\left\{ s\right\} }\hspace{5.1cm}\\
=\sum_{\sigma\in\mathfrak{S}_{p-1}}\sum_{s=1}^{p}\biggl(\sum_{\left(j_{s}\right)\in J_{p-1,m-p+1}}2L_{y_{s}}\circ\stackrel[r=2]{p-1}{\bigcirc}\bigl(L_{x_{i}}^{j_{r}}\circ L_{y_{\sigma\left(r\right)}}\bigr)\circ L_{x_{i}}^{j_{p}}\bigl(y_{\sigma\left(p\right)}\bigr)\\
+\sum_{k=1}^{m-p}\sum_{\left(j_{s}\right)\in J_{p-1,k}}L_{y_{s}}\circ\stackrel[r=2]{p-1}{\bigcirc}\bigl(L_{x_{i}}^{j_{r}}\circ L_{y_{\sigma\left(r\right)}}\bigr)\circ L_{x_{i}}^{j_{p}}\bigl(y_{\sigma\left(p\right)}\bigr)\biggr)\\
=\sum_{\sigma\in\mathfrak{S}_{p}}\biggl(\sum_{\left(j_{s}\right)\in L_{p,m-p}}2\stackrel[r=1]{p-1}{\bigcirc}\bigl(L_{x_{i}}^{j_{r}}\circ L_{y_{\sigma\left(r\right)}}\bigr)\circ L_{x_{i}}^{j_{p}}\bigl(y_{\sigma\left(p\right)}\bigr)\hspace{2.4cm}\\
+\sum_{k=1}^{m-1}\sum_{\left(j_{s}\right)\in L_{p,k}}\stackrel[r=1]{p-1}{\bigcirc}\bigl(L_{x_{i}}^{j_{r}}\circ L_{y_{\sigma\left(r\right)}}\bigr)\circ L_{x_{i}}^{j_{p}}\bigl(y_{\sigma\left(p\right)}\bigr)\biggr)\hspace*{1cm}
\end{align*}
because $\bigcup_{s=1}^{p}\left\{ s\right\} \times\mathfrak{S}_{p-1}$
is equipotent to $\mathfrak{S}_{p}$ and noting $L_{p,k}=\left(\left(j_{s}\right)\in J_{p,k};j_{1}=0\right)$.
As with any $k\in\mathbb{N}$ we have $K_{p,k}\cup L_{p,k}=J_{p,k}$,
this concludes the proof of \ref{eq:P^p(x^m)}.
\end{proof}
The following result enables the construction of Peirce-evanescent
polynomials of arbitrary high order using Peirce-evanescent polynomials
of lower orders.
\begin{prop}
If $f,g\in\left(\Bbbk\left(\mathbb{X}\right),\cdot,\star\right)$
are Peirce-evanescent polynomials respectively of order $p$
and $q$, then the polynomial $f\times g$ is Peirce-evanescent
of order $p+q$.
\end{prop}

\begin{proof}
According to the proposition \ref{thm:Peirce(fxg)} we have
\begin{align*}
\mathscr{P}_{x_{i}}^{p+q}\left(f\times g\right)\left(x_{j},y_{k}\right)_{\begin{subarray}{c}
j\in N_{n}\\
k\in N_{p+q}
\end{subarray}} & =\sum_{P\in\mathfrak{P}\left(N_{p+q}\right)}\mathscr{P}_{x_{i}}^{\left|P\right|}\left(f\right)\left(x_{j},y_{k}\right)_{\begin{subarray}{c}
j\in N_{n}\\
k\in P
\end{subarray}}\times\mathscr{P}_{x_{i}}^{p+q-\left|P\right|}\left(g\right)\left(x_{j},y_{k}\right)_{\begin{subarray}{c}
j\in N_{n}\\
k\in N_{p+q}\setminus P
\end{subarray}}\\
 & =\sum_{P\in\mathfrak{P}\left(N_{p+q}\right);\left|P\right|\leq p}\mathscr{P}_{x_{i}}^{\left|P\right|}\left(f\right)\left(x_{j},y_{k}\right)_{\begin{subarray}{c}
j\in N_{n}\\
k\in P
\end{subarray}}\times\mathscr{P}_{x_{i}}^{p+q-\left|P\right|}\left(g\right)\left(x_{j},y_{k}\right)_{\begin{subarray}{c}
j\in N_{n}\\
k\in N_{p+q}\setminus P
\end{subarray}}\\
 & +\sum_{P\in\mathfrak{P}\left(N_{p+q}\right);\left|P\right|>p}\mathscr{P}_{x_{i}}^{\left|P\right|}\left(f\right)\left(x_{j},y_{k}\right)_{\begin{subarray}{c}
j\in N_{n}\\
k\in P
\end{subarray}}\times\mathscr{P}_{x_{i}}^{p+q-\left|P\right|}\left(g\right)\left(x_{j},y_{k}\right)_{\begin{subarray}{c}
j\in N_{n}\\
k\in N_{p+q}\setminus P
\end{subarray}.}
\end{align*}
For any $P\in\mathfrak{P}\left(N_{p+q}\right)$ such that $\left|P\right|\leq p$
we have $\mathscr{P}_{x_{i}}^{\left|P\right|}\left(f\right)\left(x_{j},y_{k}\right)_{\begin{subarray}{c}
j\in N_{n}\\
k\in P
\end{subarray}}=0$. If $P\in\mathfrak{P}\left(N_{p+q}\right)$ is such that $\left|P\right|>p$
we have $p+q-\left|P\right|<q$ and so $\mathscr{P}_{x_{i}}^{p+q-\left|P\right|}\left(g\right)\left(x_{j},y_{k}\right)_{\begin{subarray}{c}
j\in N_{n}\\
k\in N_{p+q}\setminus P
\end{subarray}}=0$.

Given $m\geq1$ and $h_{1},h_{2},\ldots,h_{m+1}\in\left(\Bbbk\left(\mathbb{X}\right),\cdot,\star\right)$
we denote by $\left\llbracket h_{1},h_{2},\ldots,h_{m+1}\right\rrbracket $
the polynomial defined recursively by $\left\llbracket h_{1}\right\rrbracket =h_{1}$
and $\left\llbracket h_{1},h_{2},\ldots,h_{k+1}\right\rrbracket =\left(\left\llbracket h_{1},h_{2},\ldots,h_{k}\right\rrbracket \right)\cdot h_{k+1}$
for any $1\leq k\leq m$.
\end{proof}
\begin{prop}
Let $m\geq1$ be an integer and $f_{1},f_{2},\ldots,f_{m+1}\in\left(\Bbbk\left(\mathbb{X}\right),\cdot,\star\right)$
homogeneous or non-homogeneous identities, then the polynomial
$\prod_{q=1}^{m+1}f_{q}$ is a Peirce evanescent identity of
order at least $m$. 
\end{prop}

\begin{proof}
Given $A$ a $\Bbbk$-algebra admitting an idempotent $e$ and
verifying the identities $f_{1},f_{2},\ldots,f_{m+1}$. According
to the proposition\ref{prop:sum_coeff_id} we have $\widehat{\varrho}_{\left(e,a_{1},\ldots,a_{p}\right)}\left(f_{k}\right)\left(x_{1},\ldots,x_{n}\right)=0$
for any $k\in N_{m+1}$. We denote $F=\left\llbracket f_{1},f_{2},\ldots,f_{m+1}\right\rrbracket $,
let us prove by induction that $\mathscr{P}_{x_{i}}^{k}\left(F\right)=0$
for all $i\in N_{n}$ and $k\in N_{m}$. To do this, we need
the following result, for any $i\in N_{n}$ and $k\in N_{m}$
we have
\begin{equation}
\begin{alignedat}{1}\mathscr{P}_{x_{i}}^{k}\left(F\right)\end{alignedat}
=\sum_{j_{1}+\cdots+j_{m+1}=k}\left\llbracket \mathscr{P}_{x_{i}}^{j_{1}}\left(f_{1}\right),\mathscr{P}_{x_{i}}^{j_{2}}\left(f_{2}\right),\ldots,\mathscr{P}_{x_{i}}^{j_{m+1}}\left(f_{m+1}\right)\right\rrbracket ,\label{eq:P^k(f1x..xfm)}
\end{equation}
which follows immediately, after applying the substitution morphism
$\widehat{\varrho}_{\left(e,a_{1},\ldots,a_{p}\right)}$ to
\begin{equation}
\begin{alignedat}{1}\mathscr{L}_{x_{i}}^{k}\left(F\right)\end{alignedat}
=\sum_{j_{1}+\cdots+j_{m+1}=k}\left\llbracket \mathscr{L}_{x_{i}}^{j_{1}}\left(f_{1}\right),\mathscr{L}_{x_{i}}^{j_{2}}\left(f_{2}\right),\ldots,\mathscr{L}_{x_{i}}^{j_{m+1}}\left(f_{m+1}\right)\right\rrbracket .\label{eq:L^k(f1x..xfm)}
\end{equation}

By induction, from the result \emph{f}) of the proposition \ref{prop:Prop_of_L^p},
we deduce easily that
\begin{equation}
\begin{alignedat}{1}\mathscr{L}_{x_{i}}\left(F\right)\end{alignedat}
=\left\llbracket \mathscr{L}_{x_{i}}\left(f_{1}\right),f_{2},\ldots,f_{m+1}\right\rrbracket +\sum_{q=2}^{m}\left\llbracket f_{1},\ldots,\mathscr{L}_{x_{i}}\left(f_{q}\right),\ldots,f_{m+1}\right\rrbracket +\left\llbracket f_{1},\ldots,f_{m},\mathscr{L}_{x_{i}}\left(f_{m+1}\right)\right\rrbracket .\label{eq:L^1 de ((-))}
\end{equation}

Thus (\ref{eq:L^k(f1x..xfm)}) is true for $k=1$. If we suppose
that (\ref{eq:L^k(f1x..xfm)}) is valid for an integer $1\leq k<m$,
we have
\begin{align*}
\begin{alignedat}{1}\mathscr{L}_{x_{i}}^{k+1}\left(F\right)\end{alignedat}
 & =\mathscr{L}_{x_{i}}\left(\mathscr{L}_{x_{i}}^{k}\left(F\right)\right)\;=\sum_{j_{1}+\cdots+j_{m+1}=k}\mathscr{L}_{x_{i}}\left(\left\llbracket \mathscr{L}_{x_{i}}^{j_{1}}\left(f_{1}\right),\mathscr{L}_{x_{i}}^{j_{2}}\left(f_{2}\right),\ldots,\mathscr{L}_{x_{i}}^{j_{m+1}}\left(f_{m+1}\right)\right\rrbracket \right)
\end{align*}

and by applying (\ref{eq:L^1 de ((-))}) we get
\begin{align*}
\mathscr{L}_{x_{i}}^{k+1}\left(F\right) & =\sum_{j_{1}+\cdots+j_{m+1}=k}\sum_{r=1}^{m+1}\left\llbracket \mathscr{L}_{x_{i}}^{j_{1}}\left(f_{1}\right),\ldots,\mathscr{L}_{x_{i}}^{j_{r}+1}\left(f_{2}\right),\ldots,\mathscr{L}_{x_{i}}^{j_{m+1}}\left(f_{m+1}\right)\right\rrbracket \\
 & =\sum_{j_{1}+\cdots+j_{m+1}=k+1}\left\llbracket \mathscr{L}_{x_{i}}^{j_{1}}\left(f_{1}\right),\ldots,\mathscr{L}_{x_{i}}^{j_{r}}\left(f_{2}\right),\ldots,\mathscr{L}_{x_{i}}^{j_{m+1}}\left(f_{m+1}\right)\right\rrbracket .
\end{align*}

Suppose now there is $1\leq p<m$ such that $\mathscr{P}_{x_{i}}^{k}\left(F\right)=0$
for all $1\leq k\leq p$. According to (\ref{eq:P^k(f1x..xfm)}),
\[
\begin{alignedat}{1}\mathscr{P}_{x_{i}}^{p+1}\left(F\right)\end{alignedat}
=\sum_{j_{1}+\cdots+j_{m+1}=p+1}\left\llbracket \mathscr{P}_{x_{i}}^{j_{1}}\left(f_{1}\right),\mathscr{P}_{x_{i}}^{j_{2}}\left(f_{2}\right),\ldots,\mathscr{P}_{x_{i}}^{j_{m+1}}\left(f_{m+1}\right)\right\rrbracket ,
\]

for any $j_{1},\ldots,j_{m+1}\in\mathbb{N}$ such that $j_{1}+\cdots+j_{m+1}=p+1$,
there is always $k\in N_{m+1}$ such that $j_{k}<p$ and so $\mathscr{P}_{x_{i}}^{j_{k}}\left(f_{k}\right)=0$
and consequently $\begin{alignedat}{1}\mathscr{P}_{x_{i}}^{p+1}\left(F\right)\end{alignedat}
=0$.
\end{proof}
\begin{cor}
For all degrees $\leq5$, there is no univariate identity which
is non-homogeneous and evanescent of order $p\geq2$ .
\end{cor}

\begin{proof}
First, let us show that there is one of degree 6. With $\mathbb{X}=\left\{ x\right\} $,
on baric algebras, the identity $x^{2}-x$ defines the gametic
algebras \cite{Lyu-94,WB-80}. Backcrossing algebras \cite{M-V-05}
are defined by the identity $\left(x^{2}-x\right)^{2}$ which
is, according to the previous proposition, a first order evanescent
Peirce polynomial. This proposition makes it possible to state
that the polynomial $\left(x^{2}-x\right)^{3}$ defines a second
order evanescent Peirce polynomial.

In \cite{RV-20} we have shown that the ideal of first order
evanescent non-homogeneous univariate identities is generated
only by the following two identities:

$\left(x^{2}x^{2}\right)x-2x^{4}+x^{3}$, by using the proposition
\ref{prop:Peirce baric}, its second order Peirce polynomial
is
\[
\mathscr{P}_{x}^{2}\left(f\right)=8x\left(\left(xy_{1}\right)\left(xy_{2}\right)\right)-4x\left(y_{1}\left(xy_{2}\right)\right)-4x\left(y_{2}\left(xy_{1}\right)\right)+2x\left(y_{1}y_{2}\right),
\]

and $x^{3}x^{2}-x^{4}-x^{3}+x^{2}$ whose the second order Peirce
polynomial is
\begin{align*}
4\left(xy_{1}\right)\left(x\left(xy_{2}\right)\right)+4\left(xy_{2}\right)\left(x\left(xy_{1}\right)\right)+4\left(xy_{1}\right)\left(xy_{2}\right)\hspace*{3cm}\\
-2y_{1}\left(x\left(xy_{2}\right)\right)-2y_{2}\left(x\left(xy_{1}\right)\right)-3y_{1}\left(xy_{2}\right)-3y_{2}\left(xy_{1}\right)+2y_{1}y_{2}.
\end{align*}
\end{proof}
\begin{prop}
Given $f_{1}\in\left(\Bbbk\left(\mathbb{X}\right),\cdot,\star\right)$
an evanescent identity of order $p$ of an $\Bbbk$-algebra $A$
admitting an idempotent $e\in A$. For any $f_{2},f_{3}\in\left(\Bbbk\left(\mathbb{X}\right),\cdot,\star\right)$
such that $\widehat{\varrho}_{\left(e,a_{1},\ldots,a_{p+1}\right)}\left(f_{2}\right)=\widehat{\varrho}_{\left(e,a_{1},\ldots,a_{p+1}\right)}\left(f_{3}\right)$
for any $a_{1},\ldots,a_{p+1}\in A$, the polynomial $\left(f_{1}\cdot f_{2}\right)f_{3}-\left(f_{1}\cdot f_{3}\right)f_{2}$
is evanescent of order $p+1$.
\end{prop}

\begin{proof}
Let $F=\left\llbracket f_{1},f_{2},f_{3}\right\rrbracket -\left\llbracket f_{1},f_{3},f_{3}\right\rrbracket $,
for any $a_{1}\in A$ we have 
\begin{align*}
\widehat{\varrho}_{\left(e,a_{1}\right)}\mathscr{L}_{x_{i}}\left(F\right) & =\sum_{j_{1}+j_{2}+j_{3}=1}\left\llbracket \widehat{\varrho}_{\left(e,a_{1}\right)}\mathscr{L}_{x_{i}}^{j_{1}}\left(f_{1}\right),\widehat{\varrho}_{\left(e,a_{1}\right)}\mathscr{L}_{x_{i}}^{j_{2}}\left(f_{2}\right),\widehat{\varrho}_{\left(e,a_{1}\right)}\mathscr{L}_{x_{i}}^{j_{3}}\left(f_{3}\right)\right\rrbracket \\
 & \hspace{2cm}-\sum_{k_{1}+k_{2}+k_{3}=1}\left\llbracket \widehat{\varrho}_{\left(e,a_{1}\right)}\mathscr{L}_{x_{i}}^{k_{1}}\left(f_{1}\right),\widehat{\varrho}_{\left(e,a_{1}\right)}\mathscr{L}_{x_{i}}^{k_{2}}\left(f_{3}\right),\widehat{\varrho}_{\left(e,a_{1}\right)}\mathscr{L}_{x_{i}}^{k_{3}}\left(f_{2}\right)\right\rrbracket 
\end{align*}

but since $\widehat{\varrho}_{\left(e,a_{1}\right)}\mathscr{L}_{x_{i}}\left(f_{1}\right)=0$
and according to proposition \ref{eq:L^1 de ((-))} $\widehat{\varrho}_{\left(e,a_{1}\right)}\left(f_{1}\right)=0$,
we get $\widehat{\varrho}_{\left(e,a_{1}\right)}\mathscr{L}_{x_{i}}\left(F\right)=0$.
Next, we prove easily by induction that 
\begin{align*}
\mathscr{L}_{x_{i}}^{p}\left(F\right) & =\sum_{j_{1}+j_{2}+j_{3}=p}\left\llbracket \mathscr{L}_{x_{i}}^{j_{1}}\left(f_{1}\right),\mathscr{L}_{x_{i}}^{j_{2}}\left(f_{2}\right),\mathscr{L}_{x_{i}}^{j_{3}}\left(f_{3}\right)\right\rrbracket -\sum_{k_{1}+k_{2}+k_{3}=p}\left\llbracket \mathscr{L}_{x_{i}}^{k_{1}}\left(f_{1}\right),\mathscr{L}_{x_{i}}^{k_{2}}\left(f_{3}\right),\mathscr{L}_{x_{i}}^{k_{3}}\left(f_{2}\right)\right\rrbracket 
\end{align*}
therefore, because $f_{1}$ is Peirce evanescent of order $p$,
if the integers $j_{1},j_{2},j_{3}$ are such that $j_{1}+j_{2}+j_{3}=p$,
then we have $j_{1}\leq p$ and thus $\widehat{\varrho}_{\left(e,a_{1},\ldots,a_{j_{1}}\right)}\mathscr{L}_{x_{i}}^{j_{1}}\left(f_{1}\right)=0$.
In a similar way we get $\widehat{\varrho}_{\left(e,a_{1},\ldots,a_{k_{1}}\right)}\mathscr{L}_{x_{i}}^{k_{1}}\left(f_{1}\right)=0$
if $k_{1}+k_{2}+k_{3}=p$. All of this implies that $\widehat{\varrho}_{\left(e,a_{1},\ldots,a_{q}\right)}\mathscr{L}_{x_{i}}^{p}\left(f\right)=0$
for any $a_{1},\ldots,a_{q}\in A$ We have also
\begin{align*}
\mathscr{L}_{x_{i}}^{p+1}\left(F\right) & =\sum_{j_{1}+j_{2}+j_{3}=p+1}\left\llbracket \mathscr{L}_{x_{i}}^{j_{1}}\left(f_{1}\right),\mathscr{L}_{x_{i}}^{j_{2}}\left(f_{2}\right),\mathscr{L}_{x_{i}}^{j_{3}}\left(f_{3}\right)\right\rrbracket \\
 & \hspace{1.5cm}-\sum_{k_{1}+k_{2}+k_{3}=p+1}\left\llbracket \mathscr{L}_{x_{i}}^{k_{1}}\left(f_{1}\right),\mathscr{L}_{x_{i}}^{k_{2}}\left(f_{3}\right),\mathscr{L}_{x_{i}}^{k_{3}}\left(f_{2}\right)\right\rrbracket .
\end{align*}
Since, for any $j_{1},k_{1}\leq p$ we have $\widehat{\varrho}_{\left(e,a_{1},\ldots,a_{j_{1}}\right)}\mathscr{L}_{x_{i}}^{j_{1}}\left(f_{1}\right)=\widehat{\varrho}_{\left(e,a_{1},\ldots,a_{k_{1}}\right)}\mathscr{L}_{x_{i}}^{k_{1}}\left(f_{1}\right)=0$,
we get for any $a_{1},\ldots,a_{p+1}\in A$,
\begin{align*}
\widehat{\varrho}_{\left(e,a_{1},\ldots,a_{p+1}\right)}\mathscr{L}_{x_{i}}^{p+1}\left(F\right) & =\widehat{\varrho}_{\left(e,a_{1},\ldots,a_{p+1}\right)}\left(\left\llbracket \mathscr{L}_{x_{i}}^{p+1}\left(f_{1}\right),f_{2},f_{3}\right\rrbracket -\left\llbracket \mathscr{L}_{x_{i}}^{p+1}\left(f_{1}\right),f_{3},f_{2}\right\rrbracket \right).
\end{align*}

Setting $\widehat{\varrho}_{\left(e,a_{1},\ldots,a_{p+1}\right)}\left(f_{2}\right)=a$
and $\widehat{\varrho}_{\left(e,a_{1},\ldots,a_{p+1}\right)}\left(f_{3}\right)=a$
where $a\in A$, the above relation gives
\[
\widehat{\varrho}_{\left(e,a_{1},\ldots,a_{p+1}\right)}\mathscr{L}_{x_{i}}^{p+1}\left(F\right)=\left(\mathscr{L}_{x_{i}}^{p+1}\left(f_{1}\right)\cdot a\right)a-\left(\mathscr{L}_{x_{i}}^{p+1}\left(f_{1}\right)\cdot a\right)a=0.
\]
\end{proof}
\begin{cor}
For all degrees $\leq8$, there is no univariate identity which
is homogeneous and evanescent of order $p\geq2$ .
\end{cor}

\begin{proof}
First there is an univariate homogeneous polynomial evanescent
of order $\geq2$. Indeed, with $\mathbb{X}=\left\{ x\right\} $,
let be $A$ a $\Bbbk$-algebra admitting an idempotent $e$ and
satisfying to the identity $f\left(x\right)=\left(x^{2}\right)^{3}-\left(x^{3}\right)^{2}$,
in (\cite{FT-26,RV-20}) it was shown that the polynomial $f$
is Peirce-evanescent of order 1. Then according to the above
proposition, the polynomial $g\left(x\right)=\left(f\left(x\right)x\right)x^{2}-\left(f\left(x\right)x^{2}\right)x$
is Peirce-evanescent of order 2. 

In \cite{RV-20}, we have shown that the ideal of first order
evanescent homogeneous univariate identities of degree 8 is generated
by 17 polynomials. Long and tedious calculations – which we shall
spare the reader – show that none of these seventeen identities
is Peirce-evanescent of order 2
\end{proof}
\begin{center}
\medskip{}
\par\end{center}

{\footnotesize\medskip{}
}{\footnotesize\par}

{\footnotesize\textsc{ADRESS}}{\footnotesize :}{\footnotesize\par}

{\footnotesize Institut Montpelliérain Alexander Grothendieck,
Université de Montpellier, CNRS, }{\footnotesize\par}

{\footnotesize Place Eugène Bataillon - 34090 Montpellier, France.}{\footnotesize\par}

{\footnotesize\emph{E-mail}}{\footnotesize : richard.varro@umontpellier.fr\medskip{}
}{\footnotesize\par}

{\footnotesize Université de Montpellier - Paul Valéry}{\footnotesize\par}

{\footnotesize Route de Mende - 34090 Montpellier, France.}{\footnotesize\par}

{\footnotesize\emph{E-mail}}{\footnotesize : richard.varro@umpv.fr}{\footnotesize\par}
\end{document}